\documentclass[11pt]{amsart}
\usepackage[T1]{fontenc}
\usepackage{lmodern}
\usepackage{amsmath,amssymb,mathtools}
\usepackage[colorlinks=true,allcolors=blue]{hyperref}
\newtheorem{theorem}{Theorem}[section]
\newtheorem{proposition}[theorem]{Proposition}
\newtheorem{lemma}[theorem]{Lemma}
\newtheorem{corollary}[theorem]{Corollary}
\theoremstyle{definition}
\newtheorem{example}[theorem]{Example}
\theoremstyle{remark}
\newtheorem{remark}[theorem]{Remark}
\newcommand{\Q}{\mathbb Q}
\newcommand{\Z}{\mathbb Z}
\newcommand{\catz}{\operatorname{cat}_0}
\newcommand{\fdim}{\operatorname{fdim}}
\newcommand{\Tor}{\operatorname{Tor}}
\newcommand{\Norm}{\operatorname{N}}
\newcommand{\Tr}{\operatorname{Tr}}

\newcommand{\C}{\mathcal C}
\newcommand{\CF}{\mathcal{CF}}

\newcommand{\sk}{\operatorname{sk}}

\title[Realization and growth of loop space series]{Realization and growth of loop space Poincar\'e series}
\date{}
\newcommand{\F}{\mathcal F}
\begin{document}
\author{Yang Bai}
\address{School of Mathematical Sciences, Nankai University, Tianjin 300071, P.R.China}
\email{1687694204@qq.com}

\author{Jian Liu}
\address{Mathematical Science Research Center, Chongqing University of Technology, Chongqing 400054, P.R.China}
\email{liujian@cqut.edu.cn}

\author{Xiugui Liu}
\address{School of Mathematical Sciences and LPMC, Nankai University, Tianjin 300071, P.R.China}
\email{xgliu@nankai.edu.cn}

\author{Chaoshun Yang}
\address{School of Mathematical Sciences, Nankai University, Tianjin 300071, P.R.China}
\email{1296736185@qq.com}


\begin{abstract}
We study how dimension constrains the rational homology of a based loop space. For a series prescribed by the conjugate powers of a Perron number, the sign of the leading coefficient of its reciprocal determines the least dimension of a finite simply connected realization for sufficiently large powers. A degree argument in the bar spectral sequence gives the lower bound without assuming coformality. For coformal spaces, Poincar\'e duality imposes an additional reciprocity condition. We characterize the lower endpoint of the resulting range of formal dimensions and construct realizations for infinitely many powers of every reciprocal quartic Perron number. When only the convergence radius is prescribed, its algebraic degree becomes unbounded in dimension $2k+2$ for $k$-connected complexes. In dimension four the exponential growth rates nevertheless have a sharp lower bound of $2^{1/3}$.
\end{abstract}
\maketitle
\setcounter{tocdepth}{1}
{\small\tableofcontents}
\clearpage
\section{Introduction and main results}\label{intro}

Let $X$ be a finite simply connected CW-complex. Throughout this paper, homology and cohomology are taken over $\Q$ unless otherwise specified. The Poincar\'e series of the based loop space of $X$ is
\[
 P_{\Omega X}(t)=\sum_{j\geq0}\dim H_j(\Omega X;\Q)t^j.
\]
Write $R_X$ for its radius of convergence. When $0<R_X<1$, its reciprocal is the exponential growth rate of the sequence of loop space Betti numbers, in the sense that
\[
 R_X^{-1}=\limsup_{j\to\infty}(\dim H_j(\Omega X;\Q))^{1/j}.
\]
The relationship between this radius and the rational homotopy type of $X$ has been studied by F\'elix and Thomas \cite{FT}. See also Babenko \cite{Babenko} for a discussion of growth and rationality in algebra and topology. In a different direction, Liu, Xie and Liu \cite{LXL} considered algebraic equations whose positive roots can be realized as radii of convergence of loop space Poincar\'e series. Wedges and products of spheres provide useful constructions for that realization problem.

We consider three questions. How small can a finite simply connected realization of a given series be? Which such series admit realizations satisfying Poincar\'e duality? Finally, if only the radius is retained, what can fixed dimension and connectivity tell us about its arithmetic? The distinction between the first and last questions is already visible in the family below.
\subsection{Exact realization and minimum dimension}

A Perron number is a real algebraic integer $\alpha>1$ such that each of its other conjugates has modulus strictly smaller than $\alpha$. Let $d=[\Q(\alpha):\Q]$, let $\alpha_1=\alpha,\alpha_2,\ldots,\alpha_d$ be its conjugates, and put
\begin{equation}\label{1:FN}
 F_{\alpha,N}(t)=\prod_{i=1}^d(1-\alpha_i^Nt^N),\qquad N\geq1.
\end{equation}
The coefficients of $F_{\alpha,N}$ are integers by symmetry, and the series $F_{\alpha,N}^{-1}$, if realized, has radius $\alpha^{-1}$. We call $\alpha$ reciprocal if its minimal polynomial is reciprocal, or equivalently if $\alpha^{-1}$ is a conjugate of $\alpha$. All duality spaces in the paper are rational Poincar\'e duality spaces unless integral duality is explicitly stated. The formal dimension of a duality space is denoted by $\fdim X$, and the rational LS category is normalized by $\catz(*)=0$.

Indeed, the zeros of the $i$th factor have modulus $|\alpha_i|^{-1}$, so the nearest pole of the reciprocal is at distance $\alpha^{-1}$ for every $N$. The reciprocal polynomials, however, have degrees $dN$. We abbreviate $F_{\alpha,N}$ to $F_N$ when $\alpha$ is fixed.

There is a related realization theory in symbolic dynamics. Lind \cite{Lind} characterized Perron numbers as spectral radii of primitive nonnegative integral matrices. The determinant of a weighted adjacency matrix can be expressed in terms of a clique polynomial (McMullen \cite{McMullen}), while clique polynomials occur as reciprocal Hilbert series in the theory of graph products of spheres (Bubenik and Gold \cite{BG}, and Dobrinskaya \cite{Dobrinskaya}). Taken together, these results provide a route to the unrestricted rational-radius realization problem. The point of our construction is different: we realize a specific reciprocal polynomial determined by the conjugates of a Perron number, in a small class of spaces, and prove that its dimension is minimal among all finite simply connected CW-complexes, without any formality or coformality assumption. The rational dependence results of Anick and Gulliksen \cite{AG} concern transformations between families of series and do not identify the least dimension for a fixed series. The classical Koszul-space theory \cite{Berglund} describes the simultaneous formal and coformal case; our lower bound does not assume either property. No minimal matrix size is required in the construction. The crucial additional observation is that the internal degrees of the loop homology are multiples of the power parameter $N$. This forces the first possible higher differential in the bar spectral sequence to have length at least $N+1$. The resulting survival range is sufficient to detect the leading coefficient of the prescribed reciprocal series for $N\geq d-1$.
A weak Perron number is a real algebraic integer greater than one whose conjugates have modulus at most that number. Write $\Norm(\alpha)$ for the field norm from $\Q(\alpha)$ to $\Q$. Let $\C$ be the class of spaces of the form
\begin{equation}\label{2:class}
 X=(Y\times Z)\vee W,
\end{equation}
where $Y,Z,W$ are finite wedges of spheres of dimension at least two; the empty wedge is allowed. Let $\F$ be the class of all finite simply connected CW-complexes, and let $\CF\subseteq\F$ be its coformal subclass. For a polynomial $F$ with constant term one and a class $\mathcal A$ of spaces, put
\[
 \delta_{\mathcal A}(F)=\min\{\dim X:X\in\mathcal A,\ P_{\Omega X}=F^{-1}\},
\]
with value $+\infty$ if the set is empty.
\begin{theorem}\label{2:main}
Let $\alpha$ be a Perron number of degree $d\geq2$, and let $\alpha_1=\alpha,\alpha_2,\ldots,\alpha_d$ be its conjugates. For $N\geq1$, put
\[
 F_N(t)=\prod_{i=1}^d(1-\alpha_i^Nt^N),\qquad
 \varepsilon_N=(-1)^d\operatorname{sgn}(\Norm(\alpha))^N.
\]
For all sufficiently large $N$,
\begin{equation}\label{2:optimal}
 \delta_{\C}(F_N)=\delta_{\CF}(F_N)=\delta_{\F}(F_N)
 =\begin{cases}dN+1,&\varepsilon_N<0,\\[2pt]dN+2,&\varepsilon_N>0.\end{cases}
\end{equation}
A minimum is attained by an $N$-connected formal and coformal space in $\C$, whose radius is $\alpha^{-1}$.
\end{theorem}

The formula concerns exact realization of a series, rather than the minimum dimension among spaces having radius $\alpha^{-1}$. In particular, the latter problem is not settled by Theorem \ref{2:main}. The difference between the two possible dimensions in \eqref{2:optimal} is forced by a signed homological obstruction, not by a choice of CW decomposition.

Let $\C_2$ be the subclass of $\C$ consisting of spaces with normalized rational Lusternik--Schnirelmann category two. Let $\CF_2$ and $\F_2$ be the analogous subclasses of $\CF$ and $\F$, respectively.

\begin{theorem}\label{2:catmain}
Under the hypotheses of Theorem \ref{2:main}, for all sufficiently large $N$,
\[
 \delta_{\C_2}(F_N)=\delta_{\CF_2}(F_N)=\delta_{\F_2}(F_N)
 =\max\{2N+2,\delta_{\F}(F_N)\}.
\]
The minimizing space in $\C_2$ can be chosen $N$-connected and of normalized cone length two.
\end{theorem}

A further consequence concerns the top rational homology of optimal realizations.
\begin{theorem}\label{2:topmain}
Let $N$ be sufficiently large and let $X\in\F$ realize $F_N^{-1}$ with $M=\dim X=\delta_{\F}(F_N)$. Then
\[
 \dim H_M(X;\Q)\geq |\Norm(\alpha)|^N.
\]
If $X$ is a rational Poincar\'e duality space of formal dimension $M$, then $\alpha$ is an algebraic unit.
\end{theorem}
\subsection{Duality and the endpoints of formal dimension}
The top Betti number bound detects an obstruction when a duality space attains the minimum CW dimension. We now allow arbitrary formal dimension and impose coformality. This additional hypothesis lets us use the symmetry of the entire reciprocal polynomial. Here and below the formal dimension is the degree of the fundamental class.

The next result gives a structural restriction on the reciprocal of a loop space Poincar\'e series. It is obtained by combining the bigrading of a coformal minimal model with the equality of the rational category and Toomer invariant of a Poincar\'e duality space (F\'elix, Halperin and Lemaire \cite{FHL}).
\begin{theorem}\label{1:main-structure}
Let $X$ be a finite simply connected coformal rational Poincar\'e duality space of formal dimension $m$. Then $Q_X(t)=P_{\Omega X}(t)^{-1}$ is a polynomial and
\begin{equation}\label{1:main-id}
 \deg Q_X=m-\catz(X),\qquad
 Q_X(t)=(-1)^{\catz(X)}t^{m-\catz(X)}Q_X(t^{-1}).
\end{equation}
\end{theorem}
In particular, if $P_{\Omega X}=F_{\alpha,N}^{-1}$, then $\alpha$ is an algebraic unit of even degree, $\alpha^N$ is reciprocal, and
\begin{equation}\label{1:dimset}
 \fdim X=dN+\catz(X),\qquad \catz(X)\in\{2,4,\ldots,d\}.
\end{equation}
This is a restriction on formal dimension, not merely on the dimension of a chosen CW decomposition.

We next characterize exact realizations at the lower endpoint of \eqref{1:dimset}.
\begin{theorem}\label{1:main-min}
Suppose that $\alpha$ is a Perron number of even degree $d=2k$ and that
\[
 F_{\alpha,N}(t)=1+\sum_{j=1}^{d-1}q_jt^{jN}+t^{dN}
\]
is reciprocal. The following conditions are equivalent:
\begin{enumerate}
\item $F_{\alpha,N}^{-1}$ is realized by a finite simply connected coformal rational Poincar\'e duality space of formal dimension $dN+2$.
\item $q_j\leq0$ for $1\leq j\leq d-1$, and $q_k$ is even whenever $kN+1$ is odd.
\item There is a finite $N$-connected formal and coformal rational Poincar\'e duality CW-complex of dimension and formal dimension $dN+2$ realizing $F_{\alpha,N}^{-1}$.
\end{enumerate}
If, in addition, $q_k$ is even, the space in (3) can be chosen to be a closed smooth manifold, a connected sum of products of two spheres.
\end{theorem}
The top-cell attachment construction underlying the last assertion belongs to classical inert attachment theory \cite{HL,BT}. Our use of it is to identify the precise sign and parity conditions on a conjugate polynomial. At the upper endpoint $dN+d$, any realization is necessarily formal and its cohomology is Koszul. The two endpoints are particularly useful when $d=4$, since no other formal dimension is possible.

The principal application concerns all reciprocal Perron numbers of degree four.
\begin{theorem}\label{1:main-quartic}
Let $\alpha$ be a reciprocal Perron number of degree four. There exist infinitely many positive integers $N$ and finite $N$-connected formal and coformal rational Poincar\'e duality CW-complexes $X_N$ such that
\[
 P_{\Omega X_N}(t)=F_{\alpha,N}(t)^{-1},\qquad R_{X_N}=\alpha^{-1}.
\]
More precisely:
\begin{enumerate}
\item If all four conjugates of $\alpha$ are positive, then the assertion holds for every sufficiently large odd $N$, with $\dim X_N=\fdim X_N=4N+4$ and $\catz(X_N)=4$.
\item If two conjugates are negative real numbers, then the assertion holds for every positive odd multiple of $15$, with $X_N$ a closed smooth manifold of dimension $4N+2$ and category two.
\item If $\alpha$ is a Salem number of degree four, then there are infinitely many $N$ for which $X_N$ is a closed smooth manifold of dimension $4N+2$ and category two.
\end{enumerate}
\end{theorem}
The construction used in part (1) depends on Gal's theorem on $h$-polynomials of flag triangulations of the three-sphere \cite[Theorem 3.2.1]{Gal}. His theorem, as well as its edge-subdivision construction, precedes the present problem. We apply it to the conjugate polynomials of large powers of a Perron number, use a smooth projective toric variety to obtain a Koszul Poincar\'e duality algebra, and then regrade and realize the algebra by a finite CW-complex. Thus the combinatorial realization itself is not asserted to be new. The arithmetic passage to the three cases in Theorem \ref{1:main-quartic} and the formal-dimension constraints are the focus of the paper.

Theorem \ref{1:main-quartic} does not classify all fixed exponents $N$. In particular, we leave open the existence of arbitrarily highly connected closed smooth realizations for the totally positive case, and the general existence of certain Koszul duality algebras of socle degree four. These distinctions will be made explicit in Section~\ref{quartic}.

\subsection{Arithmetic of the radius in fixed dimensions}
For the quartic realizations above the denominator degree varies while the radius stays fixed. We now reverse the order of the constraints. We fix a dimension bound and allow the whole series to vary. In particular, the next results impose no coformality or duality hypothesis.

We now consider a dimensional restriction on the realization problem. Given a positive integer $k$, we ask how complicated an algebraic number can occur as a radius of convergence if the space is $k$-connected and its dimension is bounded. This question is different from the rationality of the series itself. In fact, the examples and rational dependence results of Anick and Gulliksen \cite{AG} show that the study of loop space Poincar\'e series of four-dimensional complexes already involves substantial algebraic difficulties. Even in the case of a rational function, the degree of its denominator is not in general the algebraic degree of its radius. It is the latter degree that we study here.

For integers $k\geq1$ and $M\geq k+1$, define
\begin{equation}\label{3:defD}
 D(M,k)=\sup\left\{[\Q(R_X):\Q]:\begin{array}{l}
 X\text{ is a finite }k\text{-connected CW-complex},\\
 \dim X\leq M,\quad R_X\in(0,1)\text{ is algebraic}
 \end{array}\right\}.
\end{equation}
The next theorem determines this supremum completely.
\begin{theorem}\label{3:main}
For any integers $k\geq1$ and $M\geq k+1$,
\[
 D(M,k)=
 \begin{cases}
 M-1,& k+1\leq M\leq2k+1,\\
 \infty,& M\geq2k+2.
 \end{cases}
\]
The same conclusion holds if the spaces in \eqref{3:defD} are required to be formal and to have rational loop space Poincar\'e series.
\end{theorem}
Thus the passage from dimension $2k+1$ to dimension $2k+2$ changes the possible algebraic degrees from a bounded set to an unbounded set. In particular, a dimension bound alone cannot give an upper bound on the algebraic degree in the latter range. Our construction in the critical dimension uses a space of the form
\begin{equation}\label{3:constructionintro}
 X_{m,k,c}=\sk_{2k+2}\big((S^{k+1})^m\big)\vee\bigvee^c S^{k+1},
\end{equation}
where the skeleton is taken with respect to the standard product CW-structure. For each $m\geq3$, infinitely many values of $c$ give a radius of algebraic degree $mk+1$.

In dimension four we can give a stronger arithmetic conclusion. Recall that a Pisot number is a real algebraic integer greater than one all of whose other algebraic conjugates have modulus strictly less than one. A Pisot unit is a Pisot number which is also an algebraic unit.
\begin{theorem}\label{3:pisotmain}
For every integer $d\geq2$, there exist infinitely many Pisot units $\alpha$ of degree $d$ such that
\[
 R_X=\alpha^{-1}
\]
for a finite simply connected formal CW-complex $X$ of dimension at most four. Moreover, the loop space Poincar\'e series of $X$ is the reciprocal of an integral polynomial.
\end{theorem}
The restriction $d\geq2$ is necessary, since the only rational algebraic units are $1$ and $-1$. The theorem concerns the existence of infinitely many units in each degree; it does not assert that every Pisot unit can be realized in dimension four.

For a positive integer $d$, let $\mu(d)$ be the least dimension of a finite simply connected CW-complex $X$ with $R_X\in(0,1)$ algebraic of degree $d$.
\begin{theorem}\label{3:minimalmain}
For every positive integer $d$,
\[
 \mu(d)=\begin{cases}
 2,&d=1,\\
 3,&d=2,\\
 4,&d\geq3.
 \end{cases}
\]
The minimum may be attained by formal spaces whose loop space Poincar\'e series are rational functions.
\end{theorem}

The existence of arbitrarily high algebraic degrees in dimension four raises a different question. Can every weak Perron number occur as the reciprocal radius of a finite simply connected complex of dimension at most four? Here a weak Perron number is a real algebraic integer greater than one whose modulus is at least the modulus of any of its conjugates. We give a negative answer by determining the two smallest exponential growth rates in this dimension. Put $\lambda_X=R_X^{-1}$ (when $0<R_X<1$), and denote by $\vartheta$ the real root greater than one of $x^3-x-1$.
\begin{theorem}\label{3:gapmain}
Let $X$ be a finite simply connected CW-complex of dimension at most four. If $0<R_X<1$, then
\[
 \lambda_X\geq 2^{1/3}.
\]
If, in addition, $b_2(X)>0$, then $\lambda_X\geq4/3$. Moreover,
\begin{equation}\label{3:smallrates}
 \{\lambda_X: \dim X\leq4,\ 1<\lambda_X<4/3\}
 =\{2^{1/3},\vartheta\},
\end{equation}
where $X$ ranges over finite simply connected CW-complexes. The rational homotopy types realizing these two rates are, respectively, $S^4\vee S^4$ and $S^3\vee S^4$.
\end{theorem}
\begin{corollary}\label{3:nonrealmain}
There are infinitely many weak Perron numbers and infinitely many Perron numbers that are not reciprocal radii of finite simply connected CW-complexes of dimension at most four. In particular, neither class is contained in the set of growth rates of such complexes.
\end{corollary}
The gap theorem requires neither coformality nor rationality of the loop space series. In contrast to the construction used for Theorem \ref{3:main}, its proof uses all quadratic relation spaces that can occur in a four-dimensional Lie model. When the number of relations is small, the Golod--Shafarevich inequality bounds the radius. When it is large, the Roos--L\"ofwall formula together with the Poincar\'e--Birkhoff--Witt estimate gives the required obstruction. The low-rank cases are treated explicitly.

\subsection{Organization}
Sections~\ref{bounds}--\ref{radii} prove the dimension bound for all finite simply connected realizations and exhibit coformal minimizers. Sections~\ref{duality}--\ref{quartic} address duality, including the Koszul algebra at the upper endpoint and the quartic constructions. Sections~\ref{low}--\ref{pisot} determine the degree range and produce Pisot units. Sections~\ref{gap} and~\ref{last} describe the growth gap and its consequences.

\section{Loop space homology and a dimensional obstruction}\label{bounds}
All homology groups and Lie algebras in this paper are taken over $\Q$, unless otherwise specified. We use normalized category and cone length, so that a noncontractible wedge of simply connected spheres has category one. For a finite CW-complex $X$, write $h(X)=\max\{n:H_n(X;\Q)\ne0\}$.

For a simply connected space $X$ of finite type, let $L_X=\pi_*(\Omega X)\otimes\Q$ be its rational homotopy Lie algebra. By the Milnor--Moore theorem \cite{MM},
\[
 H_*(\Omega X;\Q)\cong U(L_X)
\]
as graded Hopf algebras. The following two identities are standard (see \cite{FHT}).
\begin{lemma}\label{2:wedge}
If $Y$ and $Z$ are simply connected spaces of finite type, then
\begin{align*}
 P_{\Omega(Y\times Z)}&=P_{\Omega Y}P_{\Omega Z},\\
 P_{\Omega(Y\vee Z)}^{-1}&=P_{\Omega Y}^{-1}+P_{\Omega Z}^{-1}-1.
\end{align*}
In particular, if $V=\bigvee_{i\geq1}\bigvee^{a_i}S^{i+1}$, with only finitely many $a_i$ nonzero, then $P_{\Omega V}^{-1}=1-\sum_i a_it^i$.
\end{lemma}

The wedge formula follows from the free product of the connected graded loop homology algebras, and the sphere formula also follows from the tensor algebra description of the homology of a looped suspension. For a polynomial $A=\sum_{i\geq1}a_it^i$ with nonnegative integral coefficients write $V(A)=\bigvee_{i\geq1}\bigvee^{a_i}S^{i+1}$.

\begin{lemma}\label{2:properties}
Every space in $\C$ is formal and coformal. If $Y$ and $Z$ in \eqref{2:class} are nontrivial wedges, then $\catz(X)=\operatorname{cl}(X)=2$. Moreover, $h(X)=\dim X$ for the indicated CW structure.
\end{lemma}
\begin{proof}
The rational Lie model of a wedge of spheres is a free graded Lie algebra on the desuspended sphere classes, with zero differential. The direct product of Lie models models a product of simply connected spaces, and the free product models a wedge (with cofibrant replacements if necessary). Over $\Q$ the free product preserves quasi-isomorphisms of positively graded differential graded Lie algebras, as follows by applying universal enveloping algebras, the PBW theorem and the tensor-word decomposition of a free product of augmented algebras. Thus a zero-differential model for $X$ is
\[
 ((\mathbb L(U)\oplus\mathbb L(V))*\mathbb L(T),0),
\]
where $U,V,T$ consist of the desuspended sphere generators of $Y,Z,W$. This proves coformality. Formality follows from the corresponding closure properties of formal simply connected spaces under products and wedges: the product is modeled by the tensor product of commutative models and the wedge by the pullback over the augmentation. For augmented connected models this pullback is the direct sum of the augmentation ideals with common unit, and it preserves quasi-isomorphisms. Each sphere is formal, hence so is $X$.

The product $Y\times Z$ is obtained from $Y\vee Z$ by attaching the product cells; their attaching maps are the Whitehead products of the sphere inclusions. Wedging $W$ at the first stage gives a two-stage cone decomposition. Consequently $\catz(X)\leq\operatorname{cl}(X)\leq2$. The product of any nonzero positive-dimensional sphere classes from the two factors is nonzero in $H^*(Y\times Z;\Q)$ and remains nonzero in $H^*(X;\Q)$. The cup-length bound gives the reverse inequality. Finally, the K\"unneth theorem and the wedge decomposition show that the highest cell dimension is also the highest degree of nonzero rational homology.
\end{proof}

Recall that coformality means that the rational differential graded Lie model is quasi-isomorphic to $(L_X,0)$; see \cite{NM,Berglund}. It follows that the Chevalley--Eilenberg chains of $L_X$ compute the homology of $X$. Since the Lie differential vanishes, the internal degree is preserved by the Chevalley--Eilenberg differential. This gives a direct sum decomposition, not merely a filtration.

\begin{proposition}\label{2:obstruction}
Let $X\in\CF$, and put $A=U(L_X)$. Then $P_{\Omega X}^{-1}$ is an integral polynomial. Writing $Q(t)=P_{\Omega X}^{-1}=1+\sum_{j\geq1}q_jt^j$, one has
\begin{equation}\label{2:signbound}
 h(X)\geq j+1\quad(q_j<0),\qquad
 h(X)\geq j+2\quad(q_j>0).
\end{equation}
If $D=\deg Q\geq1$, then in particular
\[
 \dim X\geq h(X)\geq \begin{cases}D+1,&q_D<0,\\[2pt]D+2,&q_D>0.\end{cases}
\]
\end{proposition}
\begin{proof}
Let $\beta_{p,q}=\dim\Tor^A_{p,q}(\Q,\Q)$, where $p$ is the resolution degree and $q$ the internal degree. The identification of the Chevalley--Eilenberg complex with the derived tensor product over $U(L_X)$ yields
\begin{equation}\label{2:tor}
 H_n(X;\Q)\cong\bigoplus_{p+q=n}\Tor^A_{p,q}(\Q,\Q).
\end{equation}
The total grading in this identity is essential: suspension in the Chevalley--Eilenberg complex contributes one for each Lie factor. In particular $\beta_{p,q}=0$ if $p+q>h(X)$. The minimal graded free resolution of the trivial $A$-module has in resolution degree $p$ the free module with $\beta_{p,q}$ generators in internal degree $q$. Taking Hilbert series and using the Euler--Poincar\'e identity gives
\begin{equation}\label{2:euler}
 P_A(t)^{-1}=\sum_{p,q}(-1)^p\beta_{p,q}t^q.
\end{equation}
All sums on the right are finite by \eqref{2:tor} and finiteness of $X$. For $j>0$, the term $\beta_{0,j}$ vanishes. If $q_j<0$, there is an odd $p\geq1$ with $\beta_{p,j}>0$. If $q_j>0$, there is an even $p\geq2$ with $\beta_{p,j}>0$. In either case \eqref{2:tor} gives $H_{p+j}(X;\Q)\ne0$. This proves \eqref{2:signbound}.
\end{proof}

\begin{corollary}\label{2:top}
Suppose $Q$ has degree $D\geq1$. If $X\in\CF$ realizes $Q^{-1}$ and $\dim X=D+1$ with $q_D<0$, then $\dim H_{D+1}(X;\Q)\geq -q_D$. If $\dim X=D+2$ with $q_D>0$, then $\dim H_{D+2}(X;\Q)\geq q_D$.
\end{corollary}
\begin{proof}
In the first case \eqref{2:euler} implies $q_D=-\beta_{1,D}$. In the second case it implies $q_D=\beta_{2,D}-\beta_{1,D}$. Apply \eqref{2:tor} in the respective highest dimension.
\end{proof}

The coformal hypothesis in Proposition \ref{2:obstruction} gives a global splitting of the bar homology. For a general space, it is not necessary to obtain such a splitting in every degree. We show that sparsity of the loop homology suffices in a range which grows quadratically in the spacing of the nonzero degrees.

\begin{lemma}\label{2:sparse}
Let $X$ be a simply connected CW-complex of finite type, let $A=H_*(\Omega X;\Q)$, and suppose that $A_q=0$ whenever $N\nmid q$, where $N\geq1$. In the homological bar spectral sequence
\begin{equation}\label{2:barss}
 E^2_{p,q}=\Tor^A_{p,q}(\Q,\Q)\Longrightarrow H_{p+q}(X;\Q),
 \qquad d_r:E^r_{p,q}\longrightarrow E^r_{p-r,q+r-1},
\end{equation}
all entries with $q\leq N(N+1)$ survive unchanged to $E^\infty$.
\end{lemma}
\begin{proof}
Use the reduced bar construction of the augmented chain algebra of the based Moore loop space, filtered by tensor length. Its homology is $H_*(X;\Q)$ (see \cite{FHT,May}). Taking homology with respect to the internal differential gives the bar complex of $A$, and then the external differential gives the $E^2$-term in \eqref{2:barss}. The total differential lowers total degree by one, which fixes the indicated bidegree. The first-quadrant filtration is finite in each total degree, so the spectral sequence converges with the usual associated graded interpretation.

In positive filtration the normalized bar complex of $A$ is $\overline A^{\otimes p}$ before suspension. Consequently every nonzero entry on any page $r\geq2$ satisfies
\begin{equation}\label{2:support}
 q\geq pN,\qquad q\equiv0\pmod N,
\end{equation}
and the only nonzero entry in filtration zero is at $(0,0)$. A nonzero differential requires $r-1\equiv0\pmod N$, hence $r\geq N+1$ (also when $N=1$).

Suppose $q\leq N(N+1)$ and $E^r_{p,q}\ne0$. Then $p\leq N+1$. An outgoing differential has target in filtration $p-r\leq0$, and even if this filtration is zero its internal degree $q+r-1$ is positive. Thus it vanishes. An incoming differential would require a nonzero source at $(p+r,q-r+1)$, and \eqref{2:support} would imply
\[
 q\geq(p+r)N+r-1\geq pN+N(N+2),
\]
contrary to the assumed range. Neither kind of differential is possible, which proves the assertion.
\end{proof}

\begin{proposition}\label{2:generalobstruction}
Let $X$ be a finite simply connected CW-complex and suppose that
\[
 P_{\Omega X}(t)^{-1}=Q(t^N),\qquad Q(u)=1+\sum_{j=1}^d q_ju^j\in\Z[u],
 \quad q_d\ne0.
\]
For $1\leq j\leq\min\{d,N+1\}$, one has
\begin{equation}\label{2:generalsign}
 h(X)\geq jN+1\quad(q_j<0),\qquad h(X)\geq jN+2\quad(q_j>0).
\end{equation}
In particular, if $d\leq N+1$, then
\[
 \dim X\geq h(X)\geq \begin{cases}dN+1,&q_d<0,\\[2pt]dN+2,&q_d>0.\end{cases}
\]
\end{proposition}
\begin{proof}
The inverse of a series in $\Q[[t^N]]$ with constant term one is again in $\Q[[t^N]]$, so $A=H_*(\Omega X;\Q)$ satisfies the hypothesis of Lemma \ref{2:sparse}. The Euler identity \eqref{2:euler} remains valid as a formal series without coformality: for each fixed internal degree only finitely many resolution degrees contribute, since the augmentation ideal is positively graded. Equivalently, one can take the alternating sum directly in the normalized bar complex of $A$, whose tensor-length series is the geometric series in $P_A-1$ with alternating signs. Thus
\[
 q_j=\sum_{p\geq0}(-1)^p\beta_{p,jN}.
\]
If $q_j<0$ some odd $p\geq1$ contributes, whereas if $q_j>0$ some even $p\geq2$ contributes. In either case $jN\leq N(N+1)$, and Lemma \ref{2:sparse} gives $\beta_{p,jN}=\dim E^\infty_{p,jN}$. As this is a filtration quotient of $H_{p+jN}(X;\Q)$, the latter group is nonzero. This proves \eqref{2:generalsign}.
\end{proof}

\begin{corollary}\label{2:generaltop}
Under the hypotheses of Proposition \ref{2:generalobstruction}, suppose $d\leq N+1$ and \[ M=h(X)=\begin{cases}dN+1,&q_d<0,\\[2pt]dN+2,&q_d>0.\end{cases}\] Then
\[
 \dim H_M(X;\Q)\geq |q_d|.
\]
The same conclusion holds if $\dim X=M$ instead of $h(X)=M$.
\end{corollary}
\begin{proof}
By Lemma \ref{2:sparse}, $\beta_{p,dN}=0$ for $p+dN>M$. If $q_d<0$, the Euler identity gives $q_d=-\beta_{1,dN}$. If $q_d>0$, it gives $q_d=\beta_{2,dN}-\beta_{1,dN}$, so $\beta_{2,dN}\geq q_d$. The corresponding surviving entry is a quotient of consecutive filtration terms in $H_M(X;\Q)$. The assertion for CW dimension follows from Proposition \ref{2:generalobstruction}.
\end{proof}

\begin{remark}
The argument uses only a finite strip of the spectral sequence. It makes no claim of global degeneration or coformality of an arbitrary realizing space. In particular, for a fixed small value of $N$ the bound need not apply to coefficients with $j>N+1$.
\end{remark}

\section{An integral decomposition and its realization}\label{decomp}
The following elementary decomposition is the arithmetic part of our construction. It gives a finite test in any degree without requiring a classification of the roots.
\begin{proposition}\label{2:decomp}
Let $Q(t)=1-gt+\sum_{i=2}^d q_it^i\in\Z[t]$, with $d\geq2$, $q_d\ne0$, and $g\geq2$. Fix an integer $1\leq c\leq g-1$. Define $b_d=0$ and, successively for $i=d,d-1,\ldots,2$, set
\begin{equation}\label{2:rec}
 b_{i-1}=\max\left\{0,\left\lceil\frac{q_i+b_i}{c}\right\rceil\right\}.
\end{equation}
There is a decomposition
\begin{equation}\label{2:decomposition}
 Q=(1-ct)(1-B)-C,
\end{equation}
where $B,C\in t\Z_{\geq0}[t]$, $\deg B\leq d-1$ and $\deg C\leq d$, if and only if $c+b_1\leq g$.
\end{proposition}
\begin{proof}
Suppose first that the inequality holds. Put $B=\sum_{i=1}^{d-1}b_it^i$, $r_1=g-c-b_1$, and $r_i=cb_{i-1}-b_i-q_i$ for $2\leq i\leq d$. These are nonnegative integers by \eqref{2:rec}. With $C=\sum_{i=1}^dr_it^i$, comparison of coefficients proves \eqref{2:decomposition}.

Conversely, write the coefficients of another candidate $B$ as $u_i$ with $u_d=0$. The nonnegativity of $C$ forces $u_{i-1}\geq\max\{0,\lceil(q_i+u_i)/c\rceil\}$. Descending induction gives $u_i\geq b_i$ for all $i$. The linear coefficient requires $c+u_1\leq g$, proving necessity.
\end{proof}

\begin{remark}
The criterion is necessary and sufficient for the specified degree-bounded decomposition with fixed $c$, not for realization by every coformal space. Trying $c=1,\ldots,g-1$ therefore gives a finite decision procedure for this restricted algebraic problem.
\end{remark}

\begin{theorem}\label{2:generaloptimal}
Suppose the hypothesis and criterion of Proposition \ref{2:decomp} hold for some $c$. For every integer $m\geq1$,
\begin{equation}\label{2:generalformula}
 \delta_{\C}(Q(t^m))=\delta_{\CF}(Q(t^m))=
 \begin{cases}dm+1,&q_d<0,\\dm+2,&q_d>0.\end{cases}
\end{equation}
The minimum is attained by an $m$-connected formal and coformal finite CW-complex. If $m\geq d-1$, the same formula holds for $\delta_{\F}(Q(t^m))$.
\end{theorem}
\begin{proof}
Choose $B,C$ by the recursion and take
\begin{equation}\label{2:construction}
 X=\big(V(ct^m)\times V(B(t^m))\big)\vee V(C(t^m)).
\end{equation}
By Lemma \ref{2:wedge}, $P_{\Omega X}^{-1}=Q(t^m)$. Every sphere has dimension at least $m+1$, so $X$ is $m$-connected. Lemma \ref{2:properties} gives formality and coformality. If $q_d>0$, then $b_{d-1}>0$ and the product factor has dimension $dm+2$; the last wedge has dimension at most $dm+1$. If $q_d<0$, then $b_{d-1}=0$ and $r_d=-q_d>0$. The last wedge has dimension $dm+1$ and the product has dimension at most $(d-1)m+2\leq dm+1$ if both factors are nontrivial. If the second factor is a point its dimension is simply $m+1$. Thus the constructed dimension is the right side of \eqref{2:generalformula}. Proposition \ref{2:obstruction} gives the same lower bound for all coformal realizations, proving the result. If $m\geq d-1$, Proposition \ref{2:generalobstruction} supplies the same lower bound for every finite simply connected realization.
\end{proof}

\begin{remark}\label{2:slack}
If $r_1\geq1$, one may replace $b_1$ by $b_1+1$, $r_1$ by $r_1-1$ and $r_2$ by $r_2+c$. This leaves \eqref{2:decomposition} unchanged and ensures that both factors in the product are nontrivial. The new product dimension is at most the maximum of the old dimension and $2m+2$. By Lemma \ref{2:properties}, the resulting space has rational category and cone length two.
\end{remark}

\section{Perron numbers and optimal dimension}\label{optimal}
Let $\alpha$ and its conjugates be as in Theorem \ref{2:main}. For each $N\geq1$, put
\[
 Q_N(u)=\prod_{i=1}^d(1-\alpha_i^Nu)=1-g_Nu+\sum_{i=2}^d q_{i,N}u^i.
\]
The coefficients are rational algebraic integers by Galois invariance, hence integers. In fact $Q_N$ is the reciprocal of the minimal polynomial of $\alpha^N$. To see this, any embedding of $\Q(\alpha)$ into $\mathbb C$ fixing $\alpha^N$ must send $\alpha$ to a conjugate of modulus $\alpha$, hence must fix $\alpha$ by the Perron property. Separability then implies $\Q(\alpha^N)=\Q(\alpha)$.
\begin{lemma}\label{2:asymp}
For all sufficiently large $N$, the polynomial $Q_N$ satisfies the criterion of Proposition \ref{2:decomp} with $c_N=\lfloor g_N/2\rfloor$. In fact the resulting $r_{1,N}$ tends to infinity.
\end{lemma}
\begin{proof}
Put $\rho=\max_{i\geq2}|\alpha_i|<\alpha$. Then
\[
 |g_N-\alpha^N|\leq(d-1)\rho^N,
\]
so $g_N\sim\alpha^N$ and is eventually at least two. For $2\leq i\leq d$, the elementary symmetric function expression gives
\[
 |q_{i,N}|\leq \binom{d-1}{i-1}\alpha^N\rho^{(i-1)N}
 +\binom{d-1}{i}\rho^{iN}.
\]
It follows that $q_{i,N}=o(g_N^i)$. Since $c_N\sim g_N/2$, the recursion \eqref{2:rec} gives
\[
 0\leq b_{i-1,N}\leq (|q_{i,N}|+b_{i,N})/c_N+1.
\]
Starting from $b_{d,N}=0$, descending induction yields $b_{i,N}=o(g_N^i)$ for $1\leq i\leq d-1$. Hence $r_{1,N}=g_N-c_N-b_{1,N}\sim g_N/2$, which proves the assertion.
\end{proof}

\begin{proof}[Proof of Theorem \ref{2:main}]
Take $N\geq d-1$ and sufficiently large for Lemma \ref{2:asymp}. By Theorem \ref{2:generaloptimal}, with $m=N$, the polynomial $F_N(t)=Q_N(t^N)$ is realized in the claimed minimum dimension. Its degree is $dN$ since $\alpha$ and its conjugates are nonzero, and its leading coefficient is $(-1)^d\Norm(\alpha)^N$. Its inverse has poles exactly at the roots of $F_N$, since the numerator is one. The minimum modulus of these roots is $\alpha^{-1}$ by the Perron property. This proves all the assertions.
\end{proof}

\begin{proof}[Proof of Theorem \ref{2:catmain}]
If a simply connected space $X$ realizes $F_N^{-1}$, its loop homology vanishes in degrees $1,\ldots,N-1$. The inclusion of rational homotopy primitives into loop homology implies $\pi_i(X)\otimes\Q=0$ for $2\leq i\leq N$. Thus $X_{\Q}$ is $N$-connected. We use the connectivity--dimension argument for rational category (see \cite{FHT}). The fiber of the first Ganea fibration of $X_{\Q}$ is the join of two $(N-1)$-connected loop spaces, hence $2N$-connected. A lift of $X\to X_{\Q}$ exists when $\dim X\leq2N+1$, and rationalizing the lift gives category at most one. Consequently category two requires $\dim X\geq2N+2$.

Theorem \ref{2:main} supplies the other lower bound. By Lemma \ref{2:asymp}, $r_{1,N}\geq1$ for all sufficiently large $N$. Apply Remark \ref{2:slack} if the second product factor is trivial. The modified realization has category and cone length two and dimension at most the maximum of the two lower bounds. Therefore the lower bounds are attained, in all three classes.
\end{proof}

\begin{proof}[Proof of Theorem \ref{2:topmain}]
Use Corollary \ref{2:generaltop} with $q_d=(-1)^d\Norm(\alpha)^N$ and $N\geq d-1$. If $X$ is a rational Poincar\'e duality space of formal dimension $M$, then $\dim H_M(X;\Q)=1$. Since the norm is a nonzero integer, its absolute value must be one, which is equivalent to $\alpha$ being an algebraic unit.
\end{proof}

\begin{remark}
For $d\geq3$, the category-two condition does not change the minimum in Theorem \ref{2:main}; for $d=2$ it forces the minimum to be $2N+2$. In degree one, $\alpha$ is an integer at least two and the wedge of $\alpha^N$ copies of $S^{N+1}$ gives the minimum $N+1$ by Proposition \ref{2:generalobstruction} (with $d=1$). If category two is required, the identity
\[
 1-\alpha^Nt^N=(1-t^N)(1-t^N)-(\alpha^N-2)t^N-t^{2N}
\]
gives a category-two realization of dimension $2N+2$, again optimal by the connectivity--dimension argument.
\end{remark}

\section{Radii, examples and further questions}\label{radii}
We first record a consequence for weak Perron numbers. The standard characterization states that a real algebraic integer $\alpha>1$ is weak Perron if and only if some positive power of $\alpha$ is Perron (see \cite{Brunotte,Lind}).
\begin{corollary}\label{2:radius}
For a real number $\alpha>1$, the following conditions are equivalent:
\begin{enumerate}
\item $\alpha$ is a weak Perron number.
\item There exists a finite simply connected CW-complex $X$ such that $P_{\Omega X}\in\Q(t)$ and $R_X=\alpha^{-1}$.
\item For every $k\geq1$, there exists a finite $k$-connected space $X\in\C_2$ with $R_X=\alpha^{-1}$.
\end{enumerate}
\end{corollary}
\begin{proof}
Suppose (1) holds and let $\theta=\alpha^l$ be Perron for some $l\geq1$. Apply the construction in Section~\ref{optimal} to $\theta$ with exponent $N$ large, but replace the sphere degree multiplier $N$ by $lN$. The resulting series is $Q_N(t^{lN})^{-1}$ and has radius $\theta^{-1/l}=\alpha^{-1}$. The slack adjustment gives category two. If $\theta$ is integral, the degree-one construction in the preceding remark works with multiplier $lN$ as well. Taking $lN\geq k$ proves (3). Lemma \ref{2:wedge} gives (3)$\Rightarrow$(2).

Suppose (2) holds. The rational power series has integral coefficients, hence by Fatou's lemma it has a reduced representation $A(t)/B(t)$ with $A,B\in\Z[t]$, $B(0)=1$ (see \cite{BR}). Pringsheim's theorem implies that the positive radius $R_X$ is a singularity, so $B(\alpha^{-1})=0$. The reciprocal polynomial of $B$ is monic integral, hence $\alpha$ is an algebraic integer. Every conjugate $\alpha'$ of $\alpha$ gives a zero $(\alpha')^{-1}$ of $B$, which is a pole since $A,B$ are coprime. By the definition of the radius, $|\alpha'|\leq\alpha$. This proves (1).
\end{proof}

\begin{corollary}
Let $Q\in\Z[t]$ with $Q(0)=1$. Suppose it has a positive root $r\in(0,1)$ of minimum modulus among all its complex roots. For every $k\geq1$ there is a finite $k$-connected space $X\in\C_2$ with $R_X=r$.
\end{corollary}
\begin{proof}
The reciprocal $r^{-1}$ is a weak Perron number by the same monic-polynomial and conjugate argument as above. Apply Corollary \ref{2:radius}.
\end{proof}

The nonnegativity of the Taylor coefficients of $Q^{-1}$ is not needed for the last corollary. It is sufficient that the positive root be of minimum modulus. This statement is only a radius realization result; the exact realization of $Q^{-1}$ without a power transformation is a different problem.

\begin{example}[Quadratic case]
Let $Q=1-gt+rt^2$, $g\geq2$. For $r>0$ the criterion of Proposition \ref{2:decomp} is equivalent to $r\leq\lfloor g^2/4\rfloor$, since it asks for $c(g-c)\geq r$. The minimum dimension of a finite simply connected realization of $Q(t^m)^{-1}$ is then $2m+2$. If $r<0$, a wedge of $g$ spheres of dimension $m+1$ and $-r$ spheres of dimension $2m+1$ realizes the series in minimum dimension $2m+1$. This recovers the quadratic construction of \cite{LXL} and adds the dimensional conclusion.
\end{example}

\begin{example}[Golden ratio]
Let $\alpha=(1+\sqrt5)/2$. Its degree is two and its norm is $-1$. If $L_N$ denotes the $N$th Lucas number, then
\[
 F_N(t)=1-L_Nt^N+(-1)^Nt^{2N}.
\]
For odd $N$, the wedge of $L_N$ copies of $S^{N+1}$ and one $S^{2N+1}$ realizes the minimum dimension $2N+1$. For even $N$, the minimum is $2N+2$; indeed $L_N\geq3$ and the quadratic criterion holds. For sufficiently large $N$ the category-two minimum is $2N+2$ in either case.
\end{example}

\begin{example}[A cubic example]
Let $\alpha$ be the real root of $x^3-x-1$. The polynomial is irreducible by the rational root test and has just one real root, which is greater than one. Its complex conjugate roots have modulus $\alpha^{-1/2}$, since the norm is one. Thus $\alpha$ is Perron. The minimum dimension is $3N+1$ for all sufficiently large $N$, also with category two. For instance at $N=5$, Newton identities give $Q_5(u)=1-5u+4u^2-u^3$. Taking $c=2$, the recursion gives $B=2u$, $C=u+u^3$. Hence
\[
 X=((S^6\vee S^6)\times(S^6\vee S^6))\vee S^6\vee S^{16}
\]
has the required series, dimension $16$ and category two. Its dimension is minimal among all finite simply connected realizations by Proposition \ref{2:generalobstruction}.
\end{example}

\begin{example}[A nonunit Perron number]
Let $\alpha=2+\sqrt2$, with minimal polynomial $x^2-4x+2$. Its other conjugate is $2-\sqrt2$ and its norm is two. At $N=1$ the polynomial is $1-4t+2t^2=(1-2t)^2-2t^2$. The space
\[
 ((S^2\vee S^2)\times(S^2\vee S^2))\vee S^3\vee S^3
\]
has dimension four and is optimal. For all sufficiently large $N$, every optimal finite simply connected realization of $F_N^{-1}$ has dimension $2N+2$ and top Betti number at least $2^N$. In particular no such realization is a rational Poincar\'e duality space of that dimension.
\end{example}

We conclude with two questions. First, Proposition \ref{2:generalobstruction} removes coformality in the range $d\leq N+1$. For small exponents outside this range, the bar spectral sequence may have higher differentials. It remains to determine whether the same dimensional obstruction holds there, or whether a non-coformal realization can reduce the dimension. Second, Corollary \ref{2:radius} does not give an optimal dimension when only the radius is prescribed. It would be interesting to determine the minimum dimension in that problem, even within $\C$. The Poincar\'e duality obstruction in Theorem \ref{2:topmain} concerns exact realizations at the minimum dimension; it does not exclude larger-dimensional realizations or realizations of the radius alone.

\medskip
The preceding constructions allow considerable freedom in the top homology. The next section examines what survives when the multiplication pairing in complementary degrees is required to be perfect.

\section{Bigraded duality and arithmetic obstructions}\label{duality}
We use the conventions on rational models in \cite{FHT,NM}. If $X$ is simply connected and coformal, let $L=\pi_*(\Omega X)\otimes\Q$. The Chevalley--Eilenberg cochain algebra of $(L,0)$ is a quadratic minimal Sullivan model $(\Lambda V,d_2)$ of $X$, with $V^{j+1}\cong(L_j)^\vee$. Give a generator $v\in V^{j+1}$ bidegree $(1,j)$. The differential has bidegree $(1,0)$, and the ordinary cohomological degree is the sum of the two bidegrees. Denote the induced decomposition of cohomology by $H^{p,q}$ and set $h_{p,q}=\dim H^{p,q}$. In particular, $H^{0,0}=\Q$ and $H^{0,q}=0$ for $q>0$.

\begin{lemma}\label{1:euler}
If $X$ is a finite simply connected coformal CW-complex, then
\begin{equation}\label{1:euler-eq}
 P_{\Omega X}(t)^{-1}=\sum_{p,q\geq0}(-1)^ph_{p,q}t^q.
\end{equation}
If $H_*(\Omega X;\Q)$ is supported in degrees divisible by $N$, then $H^{p,q}=0$ unless $q\in N\Z$ and $q\geq pN$.
\end{lemma}
\begin{proof}
The Milnor--Moore theorem \cite{MM} identifies $H_*(\Omega X;\Q)$ with $U(L)$. The Chevalley--Eilenberg resolution computes $\Tor^{U(L)}_{p,q}(\Q,\Q)$, whose dual is $H^{p,q}$. The Euler characteristic of a graded free resolution of the trivial module gives \eqref{1:euler-eq}. In each internal degree the alternating sum is finite since $L$ is positively graded. Moreover, the right side of \eqref{1:euler-eq} is a polynomial because $X$ has finite-dimensional total rational cohomology. If $U(L)$ is supported in degrees divisible by $N$, then so is its primitive Lie algebra $L$. The asserted support restriction follows either from the bar complex of $U(L)$ or from the indicated grading on $V$.
\end{proof}

\begin{proof}[Proof of Theorem \ref{1:main-structure}]
Let the fundamental cohomology class of $X$ have bidegree $(r,s)$, with $r+s=m$. It is homogeneous because $H^m(X;\Q)$ is one-dimensional. The cup product is bigraded. Nondegeneracy of the ordinary Poincar\'e pairing then implies nondegenerate pairings
\[
 H^{p,q}\otimes H^{r-p,s-q}\longrightarrow H^{r,s}.
\]
In particular, $h_{p,q}=h_{r-p,s-q}$, and no nonzero cohomology class can have $p>r$ or $q>s$. The fundamental class has word length $r$. In a quadratic minimal model the differential increases word length by exactly one, so a nonzero class of length $p$ cannot be represented by a cocycle supported in strictly greater word lengths. The largest word length of a nonzero class is consequently $r$, which is exactly the Toomer invariant $e_0(X)$. By the Poincar\'e duality theorem for rational category \cite{FHL}, $\catz(X)=e_0(X)=r$.

Using Lemma \ref{1:euler} and the above duality,
\[
 Q_X(t)=\sum_{p,q}(-1)^ph_{p,q}t^q
       =(-1)^rt^sQ_X(t^{-1}).
\]
Since $Q_X(0)=1$, the last expression shows that $\deg Q_X=s$ and its leading coefficient is $(-1)^r$. This proves \eqref{1:main-id}.
\end{proof}

\begin{lemma}\label{1:power}
For every Perron number $\alpha$ and every $N\geq1$, one has $\Q(\alpha^N)=\Q(\alpha)$. In particular, the numbers $\alpha_i^N$ are pairwise distinct and are the conjugates of $\alpha^N$.
\end{lemma}
\begin{proof}
The extension $\Q(\alpha)/\Q(\alpha^N)$ is separable. Every embedding into $\mathbb C$ fixing $\alpha^N$ sends $\alpha$ to some $\alpha_i$ satisfying $\alpha_i^N=\alpha^N$. The strict Perron inequality gives $\alpha_i=\alpha$. Hence this extension has degree one. The assertion about the conjugates follows.
\end{proof}

\begin{theorem}\label{1:arithmetic}
Suppose that a finite simply connected coformal rational Poincar\'e duality space $X$ realizes $F_{\alpha,N}^{-1}$. Then $\alpha$ is an algebraic unit, $d$ is even, the minimal polynomial of $\alpha^N$ is reciprocal, and \eqref{1:dimset} holds.
\end{theorem}
\begin{proof}
With the notation of the preceding proof, $s=dN$ and
\[
 (-1)^d\Norm(\alpha)^N=(-1)^r.
\]
It follows that $|\Norm(\alpha)|=1$. The reciprocal identity of Theorem \ref{1:main-structure} says that the multiset of the $\alpha_i^N$ is invariant under inversion. By Lemma \ref{1:power}, these numbers form the distinct roots of an irreducible polynomial. None is $1$ or $-1$, since $\alpha^N>1$. Thus inversion pairs all the roots, $d$ is even, and their product is one. In particular $r$ is even. The space is nontrivial, hence $r>0$. Finally, the inverse of $F_{\alpha,N}$ is supported in degrees divisible by $N$. The support assertion in Lemma \ref{1:euler} applied to the fundamental class gives $rN\leq s=dN$. This proves the result.
\end{proof}

\begin{corollary}
No Perron number of odd degree, and no Perron number which is not an algebraic unit, admits an exact coformal rational Poincar\'e duality realization at any exponent $N$.
\end{corollary}
This conclusion concerns the specified series, not all spaces having the same radius. For example, the real root of $x^3-x-1$ is a unit but cannot admit such an exact realization.

\begin{proposition}\label{1:period}
For a Perron number $\alpha$, the set of positive integers $N$ such that $F_{\alpha,N}$ is reciprocal is either empty or consists of all multiples of a positive integer $\ell$. The latter occurs precisely when $\alpha\alpha_j$ is a root of unity for some conjugate $\alpha_j$. Such a conjugate is unique and $\ell$ is the order of that root of unity.
\end{proposition}
\begin{proof}
Reciprocity implies $\alpha_j^N=\alpha^{-N}$ for some $j$, so $\alpha\alpha_j$ is a root of unity. Conversely, if this equality holds, $\alpha^{-N}$ is a conjugate of $\alpha^N$. Inverting the minimal polynomial of $\alpha^N$ and making it monic therefore leaves it unchanged, by irreducibility. Its roots occur in inversion pairs and its constant term is one, so $F_{\alpha,N}$ is reciprocal. If two distinct conjugates satisfied the root-of-unity condition, their quotient would be a root of unity. Their appropriate powers would then coincide, contrary to Lemma \ref{1:power}. The description of the set of exponents follows immediately.
\end{proof}
\begin{remark}
The arithmetic condition is effectively decidable, for instance by testing each product $\alpha\alpha_j$ in a splitting field against roots of unity. If $K$ is a splitting field of a degree $d$ polynomial, then $[K:\Q]\leq d!$ and the order $\ell$ of any root of unity in $K$ satisfies $\varphi(\ell)\leq d!$. Only finitely many positive integers satisfy this inequality. Theorem \ref{1:main-quartic} assumes that $\alpha$ itself is reciprocal; we do not replace this hypothesis by the weaker condition in Proposition \ref{1:period} without further argument.
\end{remark}

\section{Realizations in the smallest formal dimension}\label{min}
We record two elementary realization tools. By a weight grading on an algebra we mean a nonnegative integer grading in addition to its ordinary grading. The Koszul property refers to the weight grading. We use the usual graded signs when discussing the ordinary grading.

\begin{lemma}\label{1:finite}
Let $Y$ be a simply connected rational space of finite rational type, $N$-connected for some $N\geq1$. Suppose its rational homology vanishes in degrees greater than $m$ and is finite dimensional in every degree. There is a finite $N$-connected CW-complex $X$ of dimension at most $m$ and a rational equivalence $X\to Y$.
\end{lemma}
\begin{proof}
Use the relative rational Hurewicz theorem to construct a map from a finite complex to $Y$. Start with the base point, for which the relative rational homology groups in degrees at most $N$ vanish. Inductively suppose $f:X^{(i-1)}\to Y$ has $H_j(Y,X^{(i-1)};\Q)=0$ for $j<i$; here a mapping cylinder is understood. The relative rational Hurewicz map in degree $i$ is onto (indeed an isomorphism under the relative connectivity condition after rationalization). Choose finitely many relative homotopy classes whose Hurewicz images give a basis of the relative rational homology in degree $i$. Rational multiples can be cleared when selecting actual relative disk maps. Attach $i$-cells by their boundary maps and extend $f$ over these cells by the selected disks. The homology exact sequence for the triple shows that the new relative homology vanishes through degree $i$, and that the groups above $i$ are unchanged, since the attached relative cellular generators map isomorphically onto $H_i(Y,X^{(i-1)};\Q)$. All relative groups are finite dimensional at each stage. The construction starts in degree $N+1$ and ends in degree $m$; at that point there is no relative rational homology above $m$ either. Both spaces are simply connected, so the rational homology equivalence is a rational homotopy equivalence. The absence of positive cells in degrees at most $N$ gives the required integral connectivity of $X$.
\end{proof}

\begin{lemma}\label{1:koszul}
Let $B=\Q\oplus V\oplus\Q\omega$ be a positively graded commutative Poincar\'e duality algebra, where $V$ has weight one, $\omega$ has weight two and ordinary degree $m$, and multiplication on $V$ is a nondegenerate graded symmetric pairing into $\Q\omega$. Suppose $V$ contains a homogeneous hyperbolic pair $u,v$, with $u^2=v^2=0$, $uv=\omega$, and with a homogeneous complement orthogonal to the pair. Then $B$ is Koszul. If the dimensions of its degree $j+1$ weight-one components are $c_j$, the formal and coformal rational realization of $B$ has loop series
\begin{equation}\label{1:pair-series}
 P(t)=\frac{1}{1-\sum_j c_jt^j+t^{m-2}}.
\end{equation}
\end{lemma}
\begin{proof}
Choose a homogeneous basis of $V$ containing $u,v$ and place $u,v$ first in increasing order. Present $B$ as a quotient of the tensor algebra on this basis by quadratic relations: replace every quadratic word except $uv$ by its product expressed as a multiple of $uv$. The relations are homogeneous in ordinary degree whenever the coefficient of $uv$ is nonzero. These reductions decrease degree-lexicographic order (the word $uu$ is reduced to zero). The only unreduced word of length two is $uv$, and no word of length three or more is irreducible, since $u\ne v$. All overlapping reductions therefore have zero normal form. The resulting quadratic Gr\"obner basis presents the claimed algebra and gives the Koszul property by the PBW criterion \cite{Priddy}.

By Berglund's theorem \cite{Berglund}, a connected graded commutative Koszul algebra with generators in degrees at least two has a formal and coformal rational realization. Its cohomological weight grading identifies $H^{p,q}$ with the component of weight $p$ and ordinary degree $p+q$. This is the standard Koszul duality grading (or follows from the diagonal Koszul resolution of the enveloping algebra). Formula \eqref{1:pair-series} now follows from \eqref{1:euler-eq}. Alternatively, the quadratic dual is generated by the desuspensions of the elements of a basis of $V$ with a single relation of degree $m-2$.
\end{proof}

\begin{proof}[Proof of Theorem \ref{1:main-min}]
Suppose (1) holds. By Theorem \ref{1:arithmetic}, the fundamental class has bidegree $(2,dN)$. The bigraded pairing implies that $H^{2,q}$ is zero except for the fundamental class and $H^{p,q}=0$ for $p>2$. Thus
\[
 F_{\alpha,N}(t)=1-\sum_q h_{1,q}t^q+t^{dN}.
\]
We obtain $q_j=-h_{1,jN}\leq0$, and the ordinary middle degree is $kN+1$. If this is odd, nondegeneracy of its alternating pairing forces $-q_k$ to be even. Hence (2) holds.

Now suppose (2) holds and write $a_j=-q_j$. Choose a graded vector space with $a_j$ generators in degree $jN+1$, for $1\leq j\leq d-1$. Since $a_j=a_{d-j}$, it admits a nondegenerate graded symmetric pairing to degree $m=dN+2$. In unequal complementary degrees choose dual bases. In the middle degree choose hyperbolic planes and, if necessary and the middle degree is even, one additional one-dimensional symmetric summand.

We may always arrange that there is a hyperbolic pair. If some $a_j>0$ for $j\ne k$, this is automatic. Otherwise the polynomial in the variable $u=t^N$ is $1-a_ku^k+u^{2k}$. Its positive root $\alpha^{-N}$ implies $a_k=\alpha^{kN}+\alpha^{-kN}>2$, so $a_k\geq3$. The prescribed nondegenerate middle pairing then has room for a hyperbolic plane, with the required parity in the alternating case. In particular the weight-one part is nonzero.

Let $B$ be the resulting duality algebra, with all weight-one products given by this pairing. Lemma \ref{1:koszul} gives a formal and coformal rational realization with the desired loop series. Its rational type is $N$-connected because the generators have degrees at least $N+1$ (or by the rational Hurewicz theorem and the vanishing of lower cohomology). Apply Lemma \ref{1:finite} to obtain a finite $N$-connected CW-complex of dimension $m$. It has nonzero $H^m$, so its geometric dimension is exactly $m$. This proves (3), which implies (1).

Finally, assume $a_k$ is even. With the convention that summands of multiplicity zero are omitted, consider the closed smooth manifold
\begin{equation}\label{1:sum}
 M=\mathop{\#}_{j=1}^{k-1}\mathop{\#}^{a_j}
       (S^{jN+1}\times S^{(d-j)N+1})\ \#\
       \mathop{\#}^{a_k/2}(S^{kN+1}\times S^{kN+1}).
\end{equation}
It is $N$-connected, and its cohomology algebra is the preceding algebra with hyperbolic middle pairing. We justify the rational model assertion in Lemma \ref{1:connected} below. That lemma shows that $M$ is formal and coformal and has the required series.
\end{proof}

\begin{lemma}\label{1:connected}
A connected sum of products of two spheres of the same total dimension, with both sphere dimensions at least two, is formal and coformal. If its middle cohomology and its other reduced cohomology below the top are represented by sphere cells of degrees $n_1,\ldots,n_l$, and the top dimension is $m$, then its loop series is
\[
 \bigl(1-\sum_{i=1}^l t^{n_i-1}+t^{m-2}\bigr)^{-1}.
\]
\end{lemma}
\begin{proof}
The usual CW structure consists of a wedge of the sphere cells and one top cell attached by the sum of the Whitehead products of complementary pairs (see \cite{BT}). A Lie model is the free differential graded Lie algebra on generators $x_i$ of degrees $n_i-1$ and a generator $z$ of degree $m-1$, with $dx_i=0$ and $dz=\rho$, where $\rho$ is the sum of the corresponding brackets. Choose one pair $x,y$ and put $x$ highest in a monomial ordering. Since it is paired only with $y$, the leading word of $\rho$ in the tensor algebra is $xy$ up to a nonzero scalar, with $x\ne y$.

The quotient map to $(\mathbb L(x_i)/(\rho),0)$ is a quasi-isomorphism. One way to see this is the standard inert one-relator argument \cite{HL}: in the enveloping tensor differential graded algebra filter words by the degree-lexicographic order of the expanded word obtained by replacing each $z$ by $xy$, using word length in the $x_i$ as the first component of the order. Normalize the coefficient of $xy$ to one. The differential on the associated graded replaces $z$ by $xy$. The occurrences of $xy$ in an expanded word cannot overlap. For a word with at least one occurrence the resulting complex of possible marked occurrences is a tensor product of two-term contractible complexes; the signs are those of the differential on the tensor algebra. A word without an occurrence represents one surviving class in degree zero of the marking filtration. There are finitely many words of each expanded length, so the comparison with the one-relator quotient is a quasi-isomorphism. By the natural PBW splitting over $\Q$ this implies the quasi-isomorphism on Lie algebras. The quotient Lie algebra with zero differential proves coformality.

Its enveloping algebra has a quadratic Gr\"obner basis consisting of the single relation $\rho$, since the leading word has no self-overlap. In the auxiliary grading giving each $x_i$ weight one this is a Koszul algebra. Its Chevalley--Eilenberg cochains are consequently pure in cochain length and internal weight: cohomology of bidegree $(p,w)$ is zero for $p\ne w$. The projection onto the diagonal cohomology gives formality: it sends cochains of length strictly smaller than their weight to zero, and those on the diagonal to their classes. Every cochain has length at most weight, so this is multiplicative, a chain map, and a quasi-isomorphism. Finally, the normal words are exactly the words avoiding $xy$. Counting them, or using the one-relator Koszul resolution, gives the asserted loop series.
\end{proof}

\section{The largest formal dimension and low degrees}\label{max}
The other endpoint of \eqref{1:dimset} is governed by a different algebraic condition.
\begin{theorem}\label{1:max}
Suppose $X$ realizes $F_{\alpha,N}^{-1}$, where $X$ is finite, simply connected, coformal, and satisfies rational Poincar\'e duality of formal dimension $dN+d$. Write $F_{\alpha,N}(t)=\sum_{j=0}^d q_jt^{jN}$. Then $X$ is formal, $H^*(X;\Q)$ is a Koszul Poincar\'e duality algebra generated in degree $N+1$, and
\begin{equation}\label{1:max-coh}
 (-1)^jq_j\geq0,\qquad P_X(t)=\sum_{j=0}^d(-1)^jq_jt^{j(N+1)}.
\end{equation}
Conversely, the existence of a weight-graded commutative Koszul Poincar\'e duality algebra generated in ordinary degree $N+1$ with weight Hilbert series $\sum_{j=0}^d(-1)^jq_jz^j$ is sufficient for a finite $N$-connected formal and coformal rational Poincar\'e duality realization of dimension $dN+d$.
\end{theorem}
\begin{proof}
The fundamental bidegree is $(d,dN)$. If $H^{p,q}\ne0$, the support inequality and its dual give $q\geq pN$ and $dN-q\geq(d-p)N$. Thus $q=pN$. In the quadratic Sullivan model each generator has internal degree a positive multiple of $N$, so for every cochain the integer $q/N-p$ is nonnegative. Send cochains of positive $q/N-p$ to zero and those with $q/N-p=0$ to their cohomology classes. The latter are cycles since the differential preserves $q$ and increases $p$ by one. A differential landing on the diagonal is a boundary and is sent to zero. Additivity of the difference under multiplication proves that the projection is multiplicative. The cohomology is supported on the diagonal, so this map is a quasi-isomorphism, proving formality. Further, the diagonal cochains are generated by the elements of $V$ of ordinary degree $N+1$, whence the same is true of cohomology. The Koszul property follows from Berglund's theorem \cite{Berglund}; the weight grading is the cohomological grading divided by $N+1$ (a weight-one generating set forces this grading). Formula \eqref{1:max-coh} follows from Lemma \ref{1:euler}.

Conversely, realize the specified Koszul algebra by Berglund's theorem and Lemma \ref{1:finite}. The weight Hilbert series gives its reciprocal loop series by Koszul duality with desuspended generator degree $N$, hence the series is $F_{\alpha,N}^{-1}$. Its top cohomology gives precisely the asserted dimension.
\end{proof}

\begin{corollary}\label{1:quad}
Let $\alpha$ be a quadratic Perron number with minimal polynomial $x^2-Ax+B$ and put $a_N=\Tr(\alpha^N)$. A finite coformal rational Poincar\'e duality exact realization at exponent $N$ exists if and only if $B^N=1$ and $a_N$ is even whenever $N$ is even. All such spaces have formal dimension $2N+2$, with middle Betti number $a_N$ and no other positive Betti numbers below the top. If $a_N$ is even, there is a closed smooth realization.
\end{corollary}
\begin{proof}
The reciprocal polynomial is $1-a_Nt^N+B^Nt^{2N}$. Theorem \ref{1:arithmetic} forces the formal dimension to be $2N+2$. If $B^N=1$, then $a_N=\alpha^N+\alpha^{-N}>2$. Theorem \ref{1:main-min} gives exactly the stated conditions, and its proof gives the Betti numbers. The manifold assertion follows from \eqref{1:sum}.
\end{proof}
\begin{example}
For the golden ratio $\alpha=(1+\sqrt5)/2$, the norm is $-1$ and $a_N=L_N$, the $N$th Lucas number. The Lucas recurrence modulo two has period three, and $L_N$ is even precisely when $3\mid N$. Corollary \ref{1:quad} implies that exact coformal Poincar\'e duality realization is equivalent to $6\mid N$. Every admissible exponent admits a closed smooth realization. For example at $N=6$ the connected sum of nine copies of $S^7\times S^7$ has loop series $(1-18t^6+t^{12})^{-1}$.
\end{example}
\begin{corollary}
Every quadratic Perron unit has reciprocal radius $\alpha^{-1}$ realized by closed smooth formal and coformal manifolds of arbitrarily high connectivity.
\end{corollary}
\begin{proof}
For a quadratic unit the integral companion matrix belongs to $GL_2(\Z)$. Some positive power is the identity modulo two. Choose arbitrarily large even multiples $N$ of its order modulo two. Then $B^N=1$ and $a_N$ is even, so the smooth assertion of Corollary \ref{1:quad} applies.
\end{proof}

For degree four, suppose that the conjugate polynomial at exponent $N$ is reciprocal and write
\begin{equation}\label{1:quartic}
 F_{\alpha,N}(t)=1-at^N+bt^{2N}-at^{3N}+t^{4N}.
\end{equation}
Here $a>0$: the inversion pairs are $\alpha^N,\alpha^{-N}$ and a second reciprocal pair; the latter has sum strictly larger than $-(\alpha^N+\alpha^{-N})$ by the Perron property, whether the pair is real or on the unit circle.
\begin{proposition}\label{1:quartic-fixed}
For \eqref{1:quartic} the following assertions hold.
\begin{enumerate}
\item If $b\leq0$, a finite coformal rational Poincar\'e duality exact realization exists if and only if $b$ is even. Every realization then has formal dimension $4N+2$, and a closed smooth realization exists.
\item If $b>0$, realization is equivalent to the existence of a weight-graded commutative Koszul Poincar\'e duality algebra generated in ordinary degree $N+1$ with weight Hilbert series $1+az+bz^2+az^3+z^4$. Any such realization has formal dimension $4N+4$ and category four. In particular
\[
 b\leq\begin{cases}\binom{a+1}{2},&N\text{ odd},\\[2pt]\binom a2,&N\text{ even}.\end{cases}
\]
\item If $b=1$ and $a\geq2$, no such realization exists.
\end{enumerate}
\end{proposition}
\begin{proof}
The only possible formal dimensions are $4N+2$ and $4N+4$. In the former, Theorem \ref{1:main-min} applies and the middle degree $2N+1$ is odd, so $b$ must be nonpositive and even. In the latter, Theorem \ref{1:max} requires $b\geq0$. If $b=0$, the algebra generated in weight one has zero weight-two part and therefore cannot have nonzero weight-four part. Thus this endpoint is impossible when $b\leq0$. The closed realization in (1) is
\[
 \mathop{\#}^{a}(S^{N+1}\times S^{3N+1})\ \#\
 \mathop{\#}^{-b/2}(S^{2N+1}\times S^{2N+1}).
\]
When $b>0$, Theorem \ref{1:max} proves the equivalence; the bound on $b$ is the dimension of the appropriate symmetric or exterior square of the weight-one part.

For (3), suppose that $C$ is such a generated algebra with $\dim C_2=1$. Write $C_2=\Q w$, where we may take $w=yz$ for suitable $y,z\in C_1$ with nonzero product. Multiplication by $w$ from $C_1$ to $C_3$ is surjective by generation in weight one, and hence bijective because both dimensions are $a$. But if $a\geq2$, the map $x\mapsto xy$ into $C_2$ has a nonzero kernel. Such an $x$ satisfies $xw=(xy)z=0$, a contradiction.
\end{proof}
\begin{remark}
When $N$ is odd, Macaulay's growth theorem also imposes $a\leq b^{\langle2\rangle}$ on the Hilbert function in Proposition \ref{1:quartic-fixed}(2). The existence of a symmetric Hilbert function satisfying these numerical conditions is not in general enough to establish the Koszul property. The distinction between quadratic and Koszul Gorenstein algebras is essential; see \cite{MSS}.
\end{remark}

\section{Flag polytopes and the positive quartic branch}\label{flag}
Let $P$ be a four-dimensional Delzant polytope whose dual boundary complex $K$ is flag. Its smooth projective toric variety $M_P$ is simply connected and formal. The Danilov--Jurkiewicz presentation (see \cite{BP}) gives
\begin{equation}\label{1:DJ}
 H^*(M_P;\Q)=\Q[K]/(\theta_1,\theta_2,\theta_3,\theta_4),
\end{equation}
where the generators of the face ring have ordinary degree two and weight one, and the $\theta_i$ form a regular sequence of weight-one forms. Since $K$ is flag, its face ideal is generated by quadratic squarefree monomials; the face ring is Koszul. Quotienting by a regular sequence of linear forms preserves Koszulness. This argument for flag toric varieties is also described by Dotsenko \cite{Dotsenko}. Thus $H^*(M_P;\Q)$ is Koszul and $M_P$ is coformal by \cite{Berglund}. Its weight Hilbert series is the $h$-polynomial of $K$, equivalently the $h$-polynomial of $P$ under the dual convention.

\begin{proposition}\label{1:flag-realization}
Suppose a four-dimensional Delzant flag polytope has $h$-polynomial $h(z)=1+az+bz^2+az^3+z^4$. For every odd positive integer $N$ there is a finite $N$-connected formal and coformal rational Poincar\'e duality CW-complex $X_N$ of dimension $4N+4$ with
\[
 P_{\Omega X_N}(t)=\bigl(1-at^N+bt^{2N}-at^{3N}+t^{4N}\bigr)^{-1}.
\]
It has rational category four. For $N=1$, one can take $X_1=M_P$.
\end{proposition}
\begin{proof}
Write the algebra \eqref{1:DJ} as $C=\bigoplus_{j=0}^4 C_j$ in weight degrees. Assign $C_j$ ordinary degree $j(N+1)$. Because $N$ is odd, all assigned degrees are even, and graded commutativity is preserved. The weight grading, multiplication, Koszul property and perfect pairings are unchanged. The resulting algebra has the weight Hilbert series $h(z)$ and top ordinary degree $4N+4$. Berglund's theorem and Lemma \ref{1:finite} give a finite realization, and Koszul duality yields the displayed loop series. For $N=1$ the original toric manifold has the required series by Koszul duality. The rational category follows from \eqref{1:main-id}, or directly from the cup length and formality.
\end{proof}

For a symmetric quartic $h$ as above put
\begin{equation}\label{1:gamma}
 h(z)=(1+z)^4+g z(1+z)^2+Gz^2,\qquad
 g=a-4,\quad G=b-2a+2.
\end{equation}
The following combinatorial input is due to Gal, and is not an originality claim of this paper.
\begin{lemma}[Gal \cite{Gal}, with Delzant realization]\label{1:Gal}
If $g,G$ are nonnegative integers, $G>0$, $g>1$ and $4G\leq(g-1)^2$, then there is a four-dimensional Delzant flag polytope with $h$-polynomial \eqref{1:gamma}. For $G=0$ such a polytope exists for every $g\geq0$.
\end{lemma}
\begin{proof}
For $G>0$ the assumptions say that $1+(g-1)z+Gz^2$ has two negative real roots, counted with multiplicity. Gal's Theorem 3.2.1 gives a flag three-sphere with the required $h$-polynomial. We use the constructive part of his proof: the sphere is obtained by successive stellar subdivisions of edges of the join of two polygon boundaries. Equivalently, the dual polytope is obtained from a product of two polygons by successive truncations of codimension-two faces. A polygon of any prescribed number of sides at least four can be chosen Delzant, starting from a square and performing sufficiently small vertex truncations. A product of Delzant polygons is Delzant. Truncating a codimension-two face by a sufficiently small cut preserves the Delzant condition: in the dual smooth fan it is the star subdivision inserting the sum of the two primitive ray generators, and replacing either ray in each affected lattice basis preserves unimodularity. The cut can be chosen rational (and rescaled if desired), so projectivity is preserved. Edge subdivision preserves flagness: the new vertex joins the endpoints and common neighbors of the old edge, and the old edge is removed, which creates no missing face of size greater than two. These facts give a Delzant realization of the sequence in Gal's proof. For $G=0$, use the product of a square and a polygon with $g+4$ sides, for which the two quadratic $h$-polynomials multiply to \eqref{1:gamma}.
\end{proof}

\begin{remark}
The condition $4G\leq(g-1)^2$ is a sufficient condition, not a characterization of all flag three-sphere $h$-vectors. In particular, products of two polygons can give points outside this region. For further results on face enumeration and edge subdivisions, see Nevo--Petersen \cite{NP} and Aisbett--Volodin \cite{AV}. The use of a Delzant polytope here is a means of obtaining an even-degree commutative Koszul duality algebra; no claim that all Koszul duality algebras arise from polytopes is needed.
\end{remark}

For completeness, a restricted explicit family follows from one elementary truncation procedure. Let $P_p,P_q$ be Delzant polygons with $p+4,q+4$ sides, for integers $p,q\geq0$. A mixed edge in the join of their boundary complexes has a square link. Subdividing this edge increases $h(z)$ by $z(1+z)^2$. Each new subedge has the same link, so $r$ repetitions are possible for any $r\geq0$. Dually these are codimension-two truncations of the product polytope. This is a special case of the preceding classical edge-subdivision method.
\begin{corollary}\label{1:explicit}
For integers $p,q,r\geq0$, set
\[
 a=p+q+4+r,\qquad b=(p+2)(q+2)+2+2r.
\]
There is an eight-dimensional closed smooth simply connected formal and coformal toric manifold with loop series $(1-at+bt^2-at^3+t^4)^{-1}$. For every odd positive $N$ there is a finite $N$-connected formal and coformal rational Poincar\'e duality space with the same series after replacing $t$ by $t^N$.
\end{corollary}
\begin{proof}
The product before truncation has $h$-polynomial $(1+(p+2)z+z^2)(1+(q+2)z+z^2)$. Add $rz(1+z)^2$ and apply Proposition \ref{1:flag-realization}.
\end{proof}
\begin{example}\label{1:family}
Put $p=q=1$ and let $r\geq1$. The corresponding polynomials
\[
 f_r(x)=x^4-(r+6)x^3+(2r+11)x^2-(r+6)x+1
\]
are irreducible and totally positive in the sense that all their roots are positive. Indeed, on setting $y=x+x^{-1}$, the equation becomes
\[
 y^2-(r+6)y+(2r+9)=0.
\]
Its discriminant $r(r+4)$ lies strictly between $(r+1)^2$ and $(r+2)^2$, and both roots exceed two. Hence $f_r$ has four distinct positive roots forming two reciprocal pairs. The rational root test rules out linear factors. A factorization over $\Z$ into two monic quadratics would have constant terms both $1$ or both $-1$. In the first case the two $y$-roots would be integers, contrary to the discriminant. In the second case the cubic and linear coefficients would be opposites, which they are not. This proves irreducibility. The largest root is therefore a quartic reciprocal Perron number. The traces $r+6$ distinguish the different numbers in this family.

For $r=1$ the polynomial is $x^4-7x^3+13x^2-7x+1$. If $S$ is the toric blow-up of $\mathbb{CP}^1\times\mathbb{CP}^1$ at a fixed point, a toric model for the realization is the blow-up of $S\times S$ along $D_1\times D_2$, where $D_1,D_2$ are invariant projective lines. Its cohomology series is $1+7t^2+13t^4+7t^6+t^8$ and its reciprocal loop series is $1-7t+13t^2-7t^3+t^4$.
\end{example}

\section{Asymptotic quartic realization}\label{quartic}
We now prove the main theorem by considering the three possible root distributions. A reciprocal irreducible quartic has roots $\alpha,\alpha^{-1}$ and a second reciprocal pair. The latter pair is real or lies on the unit circle, since complex conjugation preserves it. In the real case write its roots as $\varepsilon\beta,\varepsilon\beta^{-1}$ with $\varepsilon=\pm1$ and $1<\beta<\alpha$. The strict inequalities follow from irreducibility and the Perron condition. In the nonreal case write the pair as $e^{i\theta},e^{-i\theta}$ with $\theta/(2\pi)$ irrational: a root of unity in the conjugate set would force the irreducible minimal polynomial to be cyclotomic. This is the degree-four Salem case.

For every $N$ let
\begin{equation}\label{1:xy}
 x_N=\alpha^N+\alpha^{-N},\quad y_N=\lambda^N+\lambda^{-N},\qquad
 a_N=x_N+y_N,\quad b_N=2+x_Ny_N,
\end{equation}
where $\lambda$ is either element of the second pair. Factoring the polynomial into the two reciprocal quadratic factors verifies that $F_{\alpha,N}=1-a_Nt^N+b_Nt^{2N}-a_Nt^{3N}+t^{4N}$. The quantities $a_N,b_N$ are integers although the individual terms $x_N,y_N$ need not be.

\begin{proof}[Proof of Theorem \ref{1:main-quartic}, part (1)]
Suppose $\lambda=\beta>1$. Then $x_N,y_N>2$, and the parameters in \eqref{1:gamma} are
\[
 g_N=a_N-4,\qquad G_N=b_N-2a_N+2=(x_N-2)(y_N-2)>0.
\]
As $N$ tends to infinity,
\[
 a_N\sim\alpha^N,\qquad G_N\sim(\alpha\beta)^N,
 \qquad \frac{G_N}{(a_N-5)^2}\longrightarrow0.
\]
Here the last limit uses $\beta/\alpha<1$. Hence for all sufficiently large $N$, $g_N>1$ and $4G_N\leq(g_N-1)^2$. Lemma \ref{1:Gal} supplies a Delzant flag polytope with the required $h$-polynomial. When $N$ is odd, Proposition \ref{1:flag-realization} supplies the $N$-connected finite duality realization, with dimension $4N+4$ and category four. Its dimension is also the only possible formal dimension since $b_N>0$.
\end{proof}

The following elementary congruence is useful in the other two cases.
\begin{lemma}\label{1:mod2}
If $f(x)=x^4-ax^3+bx^2-ax+1$ has integral coefficients and companion matrix $T$, then the characteristic polynomial of $T^N$ is $x^4+1$ modulo two whenever $15\mid N$. In particular its cubic, quadratic and linear coefficients are all even.
\end{lemma}
\begin{proof}
Reduction of $f$ modulo two is one of
\[
 (x+1)^4,\quad(x^2+x+1)^2,\quad
 (x+1)^2(x^2+x+1),\quad x^4+x^3+x^2+x+1.
\]
Over an algebraic closure of $\mathbb F_2$ the roots therefore have multiplicative order dividing $1$, $3$ or $5$. For $15\mid N$ every eigenvalue of $T^N$ is one. This implies the stated characteristic polynomial regardless of the Jordan blocks. No assertion that $T^{15}$ is itself the identity modulo two is needed.
\end{proof}

\begin{proof}[Proof of Theorem \ref{1:main-quartic}, part (2)]
If $\lambda=-\beta$ and $N$ is odd, then $y_N=-(\beta^N+\beta^{-N})$. Thus $a_N>0$ and $b_N<0$. For odd multiples of $15$, Lemma \ref{1:mod2} shows that $b_N$ is even. Proposition \ref{1:quartic-fixed}(1) gives the connected sum of $a_N$ copies of $S^{N+1}\times S^{3N+1}$ and $-b_N/2$ copies of $S^{2N+1}\times S^{2N+1}$. It is a closed smooth $N$-connected manifold with formal dimension $4N+2$ and category two. This proves the assertion.
\end{proof}

\begin{proof}[Proof of Theorem \ref{1:main-quartic}, part (3)]
For a Salem number the second pair gives $y_N=2\cos(N\theta)$. Irrationality implies that the sequence $15j\theta$ modulo $2\pi$ is dense. There are consequently infinitely many multiples $N$ of $15$ with $\cos(N\theta)<-1/2$. For these $N$, $a_N>0$ and $b_N=2+2x_N\cos(N\theta)<0$. Lemma \ref{1:mod2} implies $b_N$ is even. Proposition \ref{1:quartic-fixed}(1) again gives the desired connected sum. The radius of every series in the three cases is $\alpha^{-1}$, since the numerator is one and the poles have moduli $|\alpha_i|^{-1}$. This completes the proof of the main theorem.
\end{proof}

\begin{corollary}
For every reciprocal quartic Perron number $\alpha$ and every $k\geq1$, there exists a finite $k$-connected formal and coformal rational Poincar\'e duality space $X$ such that $R_X=\alpha^{-1}$. If $\alpha$ is a Salem number or has two negative real conjugates, $X$ may be chosen to be a closed smooth manifold.
\end{corollary}
\begin{example}
The polynomial $x^4-4x^3-2x^2-4x+1$ is an irreducible Salem polynomial: its trace-pair equation is $y^2-4y-4=0$, with roots $2\pm2\sqrt2$, one greater than two and the other in $(-2,2)$. Irreducibility follows by the same monic-quadratic factor test as in Example \ref{1:family}, and the rational root test. Already at $N=1$ its reciprocal series is realized by the closed smooth six-manifold
\[
 \bigl(\mathop{\#}^{4}(S^2\times S^4)\bigr)\#(S^3\times S^3).
\]
In contrast, $x^4-5x^3+x^2-5x+1$ has trace-pair equation $y^2-5y-1=0$, again with one root greater than two and one in $(-2,2)$. The discriminant $29$ and the monic-quadratic factor test establish irreducibility. Its largest root is also a Salem number, but Proposition \ref{1:quartic-fixed}(3) rules out exact realization at $N=1$. Theorem \ref{1:main-quartic} supplies exact realizations at infinitely many other exponents. These examples illustrate why the asymptotic theorem is not a fixed-exponent classification.
\end{example}

Three questions remain concerning duality. First, in the positive-$b$ branch of Proposition \ref{1:quartic-fixed}, determine all pairs $(a,b)$ for which there is a Koszul Poincar\'e duality algebra of weight Hilbert function $(1,a,b,a,1)$ with the parity appropriate to $N+1$. The flag construction gives a large even-degree region, but it cannot cover the entire region. Second, can the totally positive branch of Theorem \ref{1:main-quartic} be realized by closed smooth manifolds of arbitrarily high connectivity? The finite CW realization lemma does not imply smoothability; rational surgery introduces further conditions on the intersection form and Pontryagin numbers. Third, can the existence theorem be extended from reciprocal quartic Perron numbers to numbers which become reciprocal only after taking an even power, or to higher even degree? These problems are not settled by the arguments above. All nonrealization statements in this paper retain coformality and exact prescription of the series; they do not exclude noncoformal spaces or other series with the same convergence radius.

\medskip
We now drop the duality requirement and study the radius itself. In this part $k$ denotes connectivity and $M$ denotes a bound on CW dimension.

\section{The range below the critical dimension}\label{low}
We first recall two facts about rational homotopy models and loop space series. Let $(\mathbb L(V),\partial)$ denote a minimal free Quillen Lie model of a finite simply connected space $X$. Here the differential has degree $-1$, its image on $V$ is decomposable, and $V_j\cong\widetilde H_{j+1}(X;\Q)$. We use the convention that the degree of a Lie generator corresponding to a cell of dimension $i$ is $i-1$. The existence and these properties of minimal Lie models can be found in \cite{FHT}. The universal enveloping algebra of the model computes the rational chains of the based loop space up to quasi-isomorphism.

For simply connected spaces of finite type, the rational loop homology of a wedge is the coproduct of the two connected augmented loop homology algebras. This follows from the free product of Lie models, the universal enveloping algebra functor, and the K\"unneth theorem applied to alternating tensor products of augmentation ideals. Consequently,
\begin{equation}\label{3:wedge}
 P_{\Omega(X\vee Y)}(t)^{-1}=P_{\Omega X}(t)^{-1}+P_{\Omega Y}(t)^{-1}-1.
\end{equation}
Indeed, if $A,B$ are connected graded algebras with Hilbert series $h_A,h_B$, their free product has a vector space decomposition consisting of the unit and alternating tensor products of $A_+$ and $B_+$. Summing these terms gives $h_{A*B}^{-1}=h_A^{-1}+h_B^{-1}-1$. The identity is understood in $\Q[[t]]$, where the constant terms of all series are one. Also, for a sphere $S^{j+1}$, the free Lie model on one generator of degree $j$ gives $P_{\Omega S^{j+1}}(t)=(1-t^j)^{-1}$. We will repeatedly use these formulas.

\begin{proposition}\label{3:stable}
Let $X$ be a finite $k$-connected CW-complex, $k\geq1$, and suppose $\dim X\leq M\leq2k+1$. Then
\[
 X\simeq_{\Q}\bigvee_{i=k+1}^{M}\bigvee^{b_i(X)} S^i,
\]
and
\begin{equation}\label{3:stableformula}
 P_{\Omega X}(t)^{-1}=1-\sum_{i=k+1}^{M}b_i(X)t^{i-1}.
\end{equation}
\end{proposition}
\begin{proof}
In a minimal Lie model $(\mathbb L(V),\partial)$ for $X$, the hypotheses imply that $V$ is concentrated in degrees $k$ through $M-1$. Every nonzero decomposable Lie monomial has degree at least $2k$. On the other hand, the differential of a generator has degree at most $M-2\leq2k-1$. Thus the differential is zero. The free Lie algebra on $V$ with zero differential is the Lie model of the indicated wedge of spheres. Its universal enveloping algebra is the tensor algebra on $V$, and the tensor algebra Hilbert series gives \eqref{3:stableformula}.
\end{proof}

\begin{corollary}\label{3:stableclass}
For $k+1\leq M\leq2k+1$, the set of radii in $(0,1)$ of finite $k$-connected CW-complexes of dimension at most $M$ is precisely
\[
 \left\{r\in(0,1):\ \sum_{i=k}^{M-1}c_i r^i=1,\quad c_i\in\Z_{\geq0}\right\}.
\]
In particular, every such radius is algebraic of degree at most $M-1$.
\end{corollary}
\begin{proof}
By Proposition \ref{3:stable}, every series is the reciprocal of a polynomial with constant term one and nonpositive remaining coefficients. For a radius in $(0,1)$, Pringsheim's theorem implies that the radius is a positive root of its denominator. Conversely, any displayed equation with a root $r\in(0,1)$ is realized by a wedge of $c_i$ spheres of dimension $i+1$, for $k\leq i\leq M-1$. The function $\sum c_i t^i$ is strictly increasing on the positive real axis and has value one at $r$. For $|z|<r$, the triangle inequality gives $|\sum c_i z^i|<1$. Hence $r$ is the modulus of a nearest pole of the series. The degree bound is immediate.
\end{proof}

\begin{proposition}\label{3:sharpstable}
For $k+1\leq M\leq2k+1$, one has $D(M,k)=M-1$, even with the formality and rationality restrictions in Theorem \ref{3:main}.
\end{proposition}
\begin{proof}
Corollary \ref{3:stableclass} gives the upper bound. Let $p$ be a prime and take a wedge of $p$ copies of $S^M$. Its radius is $p^{-1/(M-1)}$. The polynomial $x^{M-1}-p$ is irreducible over $\Q$ by Eisenstein's criterion (the degree-one case is immediate). Taking reciprocals does not change the generated number field. Hence the radius has degree $M-1$. This wedge is formal and has a rational loop space series.
\end{proof}

\section{A family in the critical dimension}\label{family}
When $\dim X=2k+2$, the degree argument of Proposition \ref{3:stable} no longer forces the differential of the minimal Lie model to vanish. More precisely, the only possible nonzero differentials of generators are those of generators in degree $2k+1$, and their images are quadratic brackets of degree-$k$ generators. If the associated attachments are inert, the denominator of the series is still of bounded degree. To obtain unbounded algebraic degrees we use a family with non-inert attachments instead.

For $m\geq2$ and $k\geq1$, set $n=k+1$ and let
\[
 Y_{m,k}=\sk_{2n}((S^n)^m),
\]
using the CW-structure with one zero-cell and one $n$-cell on each factor. Equivalently, $Y_{m,k}$ is the union of the coordinate subproducts with at most two non-basepoint factors. Its nonzero rational Betti numbers are $b_0=1$, $b_n=m$ and $b_{2n}=\binom m2$. It is $k$-connected and has dimension $2k+2$.
\begin{lemma}\label{3:formal}
The space $Y_{m,k}$ is formal. Its cohomology algebra $B$ has generators $v_1,\ldots,v_m$ of degree $n$, with $v_i^2=0$ for every $i$ and $v_i v_j v_l=0$ for all triples. The products $v_i v_j$ for $i<j$ form a basis in degree $2n$.
\end{lemma}
\begin{proof}
The cohomology description follows from the product cellular structure and the coordinate projections. In particular, restriction to the coordinate subproduct $S^n\times S^n$ detects the corresponding product, and there are no cells in dimensions greater than $2n$.

Choose a finite pointed triangulation of each sphere and a product triangulation compatible with the coordinate subproducts. Let $\omega_i$ be a closed piecewise polynomial $n$-form representing the fundamental cohomology class on the $i$th sphere. Its square is strictly zero, since the dimension of each simplex is at most $n$. Pull back these forms by the simplicial coordinate projections (or the induced piecewise linear maps). The product of three distinct pullbacks restricts to zero on every coordinate subproduct, since at least one of the corresponding projections is constant there. Thus it is zero as a piecewise polynomial form on the whole union. The pullbacks satisfy the relations of $B$ and determine a morphism of CDGAs
\[
 (B,0)\longrightarrow A_{PL}(Y_{m,k}).
\]
The induced map in cohomology is an isomorphism by the basis description. This proves formality.
\end{proof}

We now give the calculation of the loop space series. We include the grading conventions in detail because the same calculation will be used for both parities of $k$.
\begin{proposition}\label{3:skeletseries}
For every $k\geq1$ and $m\geq2$, let
\begin{equation}\label{3:Qmk}
 Q_{m,k}(t)=(1+t)(1-t^k)^m-t+mt^{k+1}-\binom m2t^{2k+1}.
\end{equation}
Then
\[
 P_{\Omega Y_{m,k}}(t)=Q_{m,k}(t)^{-1}.
\]
If $m\geq3$, the polynomial $Q_{m,k}$ has degree $mk+1$ and leading coefficient $(-1)^m$.
\end{proposition}
\begin{proof}
Use the weight grading $B=B_0\oplus B_1\oplus B_2$ on the cohomology algebra of Lemma \ref{3:formal}, so that $B_j$ is concentrated in usual cohomological degree $nj$. Write $H_B(u)$ for its weight Hilbert series. Then
\begin{equation}\label{3:HB}
 H_B(u)=1+mu+\binom m2u^2,\qquad B_+^3=0.
\end{equation}
For the ordinary weight-graded associative algebra, its quadratic dual $B^!$ is obtained by taking the orthogonal complement of the weight-two relation space in $B_1\otimes B_1$. The latter space is spanned by $v_i\otimes v_i$ and
\[
 v_i\otimes v_j-(-1)^n v_j\otimes v_i\quad(i<j).
\]
Hence the orthogonal complement is spanned by
\[
 x_i\otimes x_j+(-1)^n x_j\otimes x_i\quad(i<j),
\]
where the $x_i$ are dual to the $v_i$. It follows that
\begin{equation}\label{3:dual}
 B^!=\frac{\Q\langle x_1,\ldots,x_m\rangle}
 {(x_i x_j-(-1)^k x_j x_i:i<j)}.
\end{equation}
There is no square relation in \eqref{3:dual}. Ordering the generators gives a basis consisting of the monomials $x_1^{e_1}\cdots x_m^{e_m}$ with $e_i\geq0$. Indeed, exchanging adjacent distinct generators introduces only the sign $(-1)^k$, and the two ways of ordering any three descending generators have the same sign. Therefore
\begin{equation}\label{3:Hdual}
 H_{B^!}(u)=(1-u)^{-m}.
\end{equation}

Let $P_B(x,y)=\sum_{p,q}\dim\Tor^B_{p,q}(\Q,\Q)x^p y^q$, where $p$ is the bar length and $q$ is the weight. For a connected associative algebra generated in weight one with $B_+^3=0$, L\"ofwall's formula \cite[Section 1.7]{Lofwall} reads
\begin{equation}\label{3:lof}
 P_B(x,y)^{-1}=\frac{1+x^{-1}}{H_{B^!}(xy)}-x^{-1}H_B(-xy).
\end{equation}
The notation on the right is valid here even though $B$ need not itself be quadratic: $B^!$ denotes the quadratic dual formed using its weight-two relations. The formula applies to the ordinary associative weight grading, without requiring ordinary commutativity.

By formality and the Eilenberg--Moore bar comparison, the loop space Betti numbers can be computed from the reduced bar complex of $(B,0)$ with the total degree $nq-p$. In passing from the ordinary weight-graded bar differential to the suspended cohomological bar differential, no dimensions change. For clarity, in the weight-graded bar complex let a tensor have homogeneous entries of weights $w_1,\ldots,w_p$. With the convention that merging entries $i,i+1$ in the suspended bar differential has sign $(-1)^{\sum_{j\leq i}(nw_j-1)}$, its sign differs from the ordinary bar sign $(-1)^i$ by $(-1)^{n\sum_{j\leq i}w_j}$. Multiplying this tensor by
\[
 (-1)^{n\sum_{j=1}^p(p-j)w_j}
\]
intertwines the differentials: upon merging the two entries the difference of the exponents is $n\sum_{j\leq i}w_j$. Thus the two bar complexes have the same bigraded homology dimensions. (A global change of the sign of the bar differential does not affect the argument.) Since $q\geq p$ on nonzero bar groups, each total degree involves only finitely many terms. Consequently,
\begin{equation}\label{3:substitution}
 P_{\Omega Y_{m,k}}(t)=P_B(t^{-1},t^n).
\end{equation}
Using $n=k+1$, equations \eqref{3:HB}, \eqref{3:Hdual} and \eqref{3:lof} give
\begin{align*}
 P_{\Omega Y_{m,k}}(t)^{-1}
 &=(1+t)(1-t^k)^m-tH_B(-t^k)\\
 &=(1+t)(1-t^k)^m-t+mt^{k+1}-\binom m2t^{2k+1}.
\end{align*}
This proves the series formula. When $m\geq3$, one has $mk+1>2k+1$, so the top term of $(1+t)(1-t^k)^m$ cannot be cancelled by the remaining terms. Its coefficient is $(-1)^m$.
\end{proof}

\begin{remark}
The same family is a polyhedral product over the complete graph on $m$ vertices, regarded as a one-dimensional simplicial complex rather than its flag completion. It is the one-skeleton of that completion. The results on polyhedral products in \cite[Section 6]{SV} provide another framework for the calculation in Proposition \ref{3:skeletseries}. For $m=2$, the space is the full product of two spheres, and \eqref{3:Qmk} reduces to $(1-t^k)^2$. The hypothesis $m\geq3$ in the degree statement is essential.
\end{remark}

\section{Irreducible specializations and the critical dimension}\label{hilbert}
For a fixed pair $(m,k)$ with $m\geq3$ and $k\geq1$, let
\[
 X_{m,k,c}=Y_{m,k}\vee\bigvee^c S^{k+1},\qquad c\in\Z_{\geq0}.
\]
These spaces are all $k$-connected and have dimension exactly $2k+2$. They are formal: one can extend the piecewise polynomial form argument of Lemma \ref{3:formal} to the wedge, using forms on the new sphere summands that are zero on the other summands. In positive degree the forms restrict to zero on the wedge point, so they assemble to global forms with the prescribed products. From \eqref{3:wedge} and Proposition \ref{3:skeletseries},
\begin{equation}\label{3:family}
 P_{\Omega X_{m,k,c}}(t)=\frac{1}{Q_{m,k}(t)-ct^k}.
\end{equation}
Although the dimension is independent of $m$, the degree of this denominator grows linearly with $m$. We next show that its full degree can be attained as an algebraic degree of the radius.

\begin{lemma}\label{3:hilbert}
Let $G(t)\in\Z[t]$ have constant term one, and suppose $\deg G>k\geq1$. Then for all positive integers $c$ outside a set of natural density zero, $G(t)-ct^k$ is irreducible over $\Q$.
\end{lemma}
\begin{proof}
Consider $G(t)-st^k$ in $\Q[t][s]$. Since $\gcd(G,t^k)=1$, it is primitive in the variable $s$. It is a linear polynomial over $\Q(t)$, so Gauss's lemma implies irreducibility in $\Q[s,t]$. Its constant coefficient in $t$ is one, which makes it primitive also as a polynomial in $t$ over $\Q[s]$. A second application of Gauss's lemma gives irreducibility in $\Q(s)[t]$.

Apply the integral specialization form of Hilbert's irreducibility theorem (see \cite[Chapter 3]{Serre}, or the thin-set formulation in \cite[Section 4]{DDP}). The exceptional integers for which the specialization is reducible are contained in a thin subset of $\Q$, whose intersection with the positive integers has natural density zero. In particular, there exist arbitrarily large positive integers $c$ for which the specialization is irreducible. The assumption on the degree ensures that the leading coefficient is unchanged under specialization. This proves the lemma.
\end{proof}

\begin{theorem}\label{3:fixedfamily}
For each $k\geq1$ and $m\geq3$, there exist infinitely many integers $c\geq2$ such that $X=X_{m,k,c}$ satisfies
\[
 [\Q(R_X):\Q]=mk+1,\qquad 0<R_X<1.
\]
In fact, the assertion holds for a set of positive integers $c$ of natural density one. Moreover, $R_X^{-1}$ is an algebraic unit whose conjugates have modulus at most $R_X^{-1}$.
\end{theorem}
\begin{proof}
By Proposition \ref{3:skeletseries}, $Q_{m,k}$ has constant term one and degree $mk+1>k$. Lemma \ref{3:hilbert} shows that the polynomial
\[
 F_c(t)=Q_{m,k}(t)-ct^k
\]
is irreducible for a set of positive integers $c$ of natural density one. We may discard $c=1$. For any $c\geq2$, a wedge of two copies of $S^{k+1}$ is a retract of $X_{m,k,c}$. The induced map in loop homology is injective, and the retract has series $(1-2t^k)^{-1}$. Therefore $R_X\leq 2^{-1/k}<1$. Also $R_X>0$, since $F_c(0)=1$ and \eqref{3:family} is rational. Pringsheim's theorem applies to this nonnegative series and gives $F_c(R_X)=0$. Since $F_c$ is irreducible of degree $mk+1$, the asserted degree follows.

Finally, the reciprocal polynomial $x^{mk+1}F_c(x^{-1})$ is monic integral, with constant term $(-1)^m$. Its root $R_X^{-1}$ is an algebraic unit. All zeros of $F_c$ are poles of the rational series \eqref{3:family}, so their moduli are at least $R_X$. Taking reciprocals proves the conjugate estimate.
\end{proof}

\begin{proof}[Proof of Theorem \ref{3:main}]
The first range follows from Proposition \ref{3:sharpstable}. If $M\geq2k+2$, Theorem \ref{3:fixedfamily} gives finite $k$-connected spaces of dimension $2k+2$ with radii of degree $mk+1$, for every $m\geq3$. These degrees are unbounded as $m$ tends to infinity. The spaces in both parts of the proof are formal and have rational loop space Poincar\'e series, which proves the additional assertion.
\end{proof}

There is a useful comparison with coformal spaces. If $X$ is a finite simply connected coformal space, the universal enveloping algebra of its rational homotopy Lie algebra is $A=H_*(\Omega X;\Q)$, and the coformal model gives
\[
 H_j(X;\Q)\cong\bigoplus_{p+q=j}\Tor^A_{p,q}(\Q,\Q).
\]
In this equation $q$ is the ordinary internal homological degree, not the weight used in Section~\ref{family}. The graded Euler characteristic of a minimal free resolution of $\Q$ over $A$ gives
\[
 P_A(t)^{-1}=\sum_{p,q\geq0}(-1)^p\dim\Tor^A_{p,q}(\Q,\Q)t^q.
\]
If $M=\dim X$ and $q>0$, a nonzero group on the right requires $p\geq1$ and $p+q\leq M$. In particular, the reciprocal is a polynomial of degree at most $M-1$. We obtain the following consequence.
\begin{corollary}\label{3:noncoformal}
For every $k\geq1$, the supremum in Theorem \ref{3:main} at $M=2k+2$ is still infinite if the spaces are required to be formal but not coformal. More precisely, every $X_{m,k,c}$ with $m\geq3$ is non-coformal, regardless of the irreducibility of its denominator.
\end{corollary}
\begin{proof}
The degree of the reciprocal series in \eqref{3:family} is $mk+1>2k+1$, whereas the preceding coformal degree bound is $2k+1$. Hence the spaces cannot be coformal. Their formality has already been established. Theorem \ref{3:fixedfamily} now proves unboundedness in this class.
\end{proof}
The coformal restriction thus removes the dimension threshold phenomenon exhibited by this family. The bound used here is a statement about the full reciprocal series, and does not assume that arbitrary formal spaces are Koszul spaces in the sense of \cite{Berglund}.

\section{Pisot units in dimension four}\label{pisot}
We now specialize to $k=1$. The preceding Hilbert irreducibility argument has the advantage of working for every $k$, but does not by itself ensure that all conjugates other than the growth rate have modulus less than one. In dimension four this stronger condition can be obtained from a direct inequality on the coefficients.

\begin{lemma}\label{3:rouche}
Let $d\geq2$ and let
\[
 f(x)=x^d-Ax^{d-1}+\sum_{j=2}^d q_jx^{d-j}\in\Z[x],
\qquad q_d=\pm1.
\]
If $A>1+\sum_{j=2}^d|q_j|$, then $f$ is irreducible and has a unique root outside the closed unit disk. This root is a Pisot unit.
\end{lemma}
\begin{proof}
On $|x|=1$ the absolute value of $-Ax^{d-1}$ is strictly larger than that of the sum of the remaining terms. By Rouch\'e's theorem, $f$ has exactly $d-1$ roots in the open unit disk and no roots on the unit circle. Moreover, $f(1)<0$ and $f(x)$ tends to positive infinity as $x$ tends to positive infinity. Hence the remaining root $\alpha$ is real and greater than one.

If $f$ were reducible, Gauss's lemma would give a nonconstant monic integral factor all of whose roots have modulus strictly less than one. Its constant coefficient would then be a nonzero integer of absolute value strictly less than one, a contradiction. Thus $f$ is the minimal polynomial of $\alpha$. Since its constant coefficient is $\pm1$, $\alpha$ is an algebraic unit, and the description of its other roots gives the Pisot property.
\end{proof}

\begin{proof}[Proof of Theorem \ref{3:pisotmain}]
Suppose first that $d\geq4$. Put $m=d-1$ and write
\[
 Q_{m,1}(t)=1-mt+\sum_{j=2}^{d}q_jt^j,
\qquad q_d=(-1)^m.
\]
This is possible by Proposition \ref{3:skeletseries}. For $X_{m,1,c}$ in \eqref{3:family}, its reciprocal polynomial is
\[
 f_c(x)=x^d-(m+c)x^{d-1}+\sum_{j=2}^{d}q_jx^{d-j}.
\]
Choose any nonnegative integer $c$ such that
\begin{equation}\label{3:dominance}
 m+c>1+\sum_{j=2}^{d}|q_j|.
\end{equation}
By Lemma \ref{3:rouche}, $f_c$ is irreducible and has a Pisot unit $\alpha_c$ as its unique root outside the closed unit disk. The other roots have modulus less than one. Since the series is the reciprocal of $t^d f_c(t^{-1})$, its nearest pole is exactly $\alpha_c^{-1}$. Thus $R_{X_{m,1,c}}=\alpha_c^{-1}$. There are infinitely many integers satisfying \eqref{3:dominance}, and their distinct monic irreducible polynomials define distinct Pisot units. All the spaces have dimension four and are formal.

For $d=2,3$, take $a\geq3$ and use
\[
 X=\bigvee^a S^2\vee S^{d+1}.
\]
Its reciprocal loop space series is $1-at-t^d$. The reciprocal polynomial $x^d-ax^{d-1}-1$ satisfies the condition of Lemma \ref{3:rouche}. Therefore these wedges of dimension at most four give infinitely many Pisot units of each of the two remaining degrees. This completes the proof.
\end{proof}

\begin{remark}
For $m\geq3$, the coefficient condition \eqref{3:dominance} can be made effective without expanding $Q_{m,1}$. The sum of the absolute values of its coefficients is at most $2^{m+1}+1+m+\binom m2$, by \eqref{3:Qmk} and the triangle inequality. Thus, for example, any integer $c\geq 2^{m+1}+2+m+\binom m2$ suffices. The exact inequality \eqref{3:dominance} is usually much less restrictive.
\end{remark}

\begin{proof}[Proof of Theorem \ref{3:minimalmain}]
A simply connected finite complex of dimension at most one is rationally contractible, so it does not have a radius in $(0,1)$. A wedge of two $2$-spheres gives the radius $1/2$ and realizes degree one. For dimension at most two, Proposition \ref{3:stable} gives only rational radii in $(0,1)$. Degree two is realized in dimension three, for instance by a wedge of two $3$-spheres, whose radius is $1/\sqrt2$. Finally, by Proposition \ref{3:stable} every radius in $(0,1)$ of a simply connected complex of dimension at most three has degree at most two. Theorem \ref{3:pisotmain} supplies realizations in dimension four for every $d\geq3$, giving the remaining equality. All the constructions used here satisfy the extra requirements in the theorem.
\end{proof}

\section{A sharp growth gap in dimension four}\label{gap}
We next prove Theorem \ref{3:gapmain}. It is important here to allow arbitrary four-dimensional complexes, rather than restricting to inert cell attachments. In particular, no rationality assumption on their loop space Poincar\'e series will be made.

\begin{proposition}\label{3:fourformula}
Let $X$ be a finite simply connected CW-complex with $\dim X\leq4$, and set $a=b_2(X)$. There is a subspace $S\subset\mathbb L^2(U)$, where $U$ is an $a$-dimensional vector space in degree one, such that, writing $r=\dim S$ and
\[
 A=T(U)/(S),\qquad h(t)=\sum_{j\geq0}\dim A_j\,t^j,
\]
we have
\begin{equation}\label{3:roosgeneral}
 P_{\Omega X}(t)^{-1}=
 \frac{1+t}{h(t)}-t(1-at+rt^2)-bt^2-ct^3,
\end{equation}
where $b=b_3(X)$, $c=b_4(X)-r\geq0$, and $(S)$ denotes the two-sided ideal generated by $S$. The coefficients of $h(t)$ are bounded above, degree by degree, by those of $P_{\Omega X}(t)$. In particular, the formula can be evaluated at each positive $t<R_X$.
\end{proposition}
\begin{proof}
A minimal Quillen model of $X$ has the form $(\mathbb L(U\oplus W\oplus Z),\partial)$, where $U,W,Z$ are concentrated in degrees $1,2,3$, respectively. The minimality of the model and the degree of the differential imply that
\[
 \partial U=\partial W=0,\qquad \partial Z\subset\mathbb L^2(U).
\]
Choose a decomposition $Z=Z_0\oplus Z_1$ such that $Z_0=\ker(\partial|_Z)$ and $\partial:Z_1\to S=\partial Z$ is an isomorphism. Then $r=\dim Z_1$ and $c=\dim Z_0$. Taking universal enveloping algebras expresses a chain algebra model for the loop space as the free product of
\[
 C=(T(U\oplus Z_1),\partial)
 \quad\text{and}\quad (T(W\oplus Z_0),0).
\]
Write $P_C(t)$ for the Hilbert series of $H_*(C)$. By the same free product argument as in \eqref{3:wedge},
\begin{equation}\label{3:corewedge}
 P_{\Omega X}(t)^{-1}=P_C(t)^{-1}-bt^2-ct^3.
\end{equation}

For completeness, we obtain the formula for $P_C$ using the weight-graded version of L\"ofwall's identity. Assign weight one to $U$ and weight two to $Z_1$. The differential preserves weight and replaces a $Z_1$-factor by a sum of two $U$-factors. Identify $Z_1$ with $S$ via $\partial$. Let $B$ be the weight-graded algebra with $B_0=\Q$, $B_1=U^\vee$, $B_2=Z_1^\vee$, and $B_j=0$ for $j>2$. Define $B_1\otimes B_1\to B_2$ to be dual to the injection $Z_1\to U\otimes U$ given by $\partial$. This product is surjective. It is associative since all products of three positive-weight elements vanish. Also $S$ consists of symmetric tensors, because the Lie generators in $U$ have odd degree. Thus $B$ is commutative when $B_j$ is placed in cohomological degree $2j$.

The chain algebra $C$ is the totalization, with degrees $2q-p$, of the dual of the ordinary weight-graded bar complex of $B$ (here $p$ is tensor length and $q$ is weight). Indeed, both differentials are determined by the dual of the above multiplication; all suspended generators are odd, so the signs in their derivation rules agree. A global choice of sign on the differential is immaterial. Hence
\[
 P_C(t)=P_B(t^{-1},t^2).
\]
The quadratic dual of $B$ is $A$, since its relation space is the orthogonal complement of the kernel of $B_1\otimes B_1\to B_2$. Formula \eqref{3:lof}, now with $H_B(u)=1+au+ru^2$, gives
\[
 P_C(t)^{-1}=(1+t)h(t)^{-1}-t(1-at+rt^2).
\]
This is the four-dimensional formula of Roos \cite{Roos}, in the grading used here. Combining it with \eqref{3:corewedge} proves \eqref{3:roosgeneral}.

Finally, the inclusion of $T(U)$ in $C$ induces an injection $A\to H_*(C)$. To see this, use the number of $Z_1$-factors as an auxiliary degree. The differential lowers it by one, and all elements of $T(U)$ are cycles. Its boundaries in auxiliary degree zero are precisely the ideal generated by $S$, since these are the images of the words containing exactly one $Z_1$-factor. Thus the image is isomorphic to $A$. The free product decomposition of homology injects $H_*(C)$ into $H_*(\Omega X;\Q)$, giving the coefficient estimate. All series in \eqref{3:roosgeneral} therefore converge for $0<t<R_X$, and their denominators there are strictly positive. The formal identity can be multiplied through by $h(t)P_{\Omega X}(t)$ before evaluation, so it is valid throughout this interval.
\end{proof}

\begin{lemma}\label{3:twoestimates}
With the notation of Proposition \ref{3:fourformula}, the following two inequalities hold:
\begin{align}
 (1-at+rt^2)h(t)&\succeq1,\label{3:GSineq}\\
 h(t)&\succeq\frac{(1+t)^a}{(1-t^2)^{\binom{a+1}{2}-r}},\label{3:PBWineq}
\end{align}
where $\succeq$ denotes coefficientwise inequality of formal series. In particular, both inequalities may be evaluated at any $0<t<\min\{R_X,1\}$.
\end{lemma}
\begin{proof}
The first inequality is the quadratic case of the Golod--Shafarevich inequality. One can see it directly from the beginning of the graded free resolution of the trivial $A$-module. Since $A$ is generated by $a$ elements of degree one with $r$ independent relations of degree two, there is an exact sequence
\[
 0\longrightarrow K\longrightarrow A\otimes S
 \longrightarrow A\otimes U\longrightarrow A\longrightarrow\Q\longrightarrow0,
\]
where $S$ is placed in degree two. Taking graded Euler characteristics yields $(1-at+rt^2)h(t)=1+H_K(t)$, as required.

For the second inequality, $A$ is the enveloping algebra of the graded Lie algebra $\mathfrak g=\mathbb L(U)/(S)_{\mathrm{Lie}}$. Its first two homogeneous components have dimensions $a$ and $\binom{a+1}{2}-r$, respectively. The former is odd and the latter is even. The graded Poincar\'e--Birkhoff--Witt theorem, applied to a homogeneous ordered basis of $\mathfrak g$, gives the product of an exterior factor for each odd basis element and a polynomial factor for each even one. Keeping only the factors in degrees one and two proves \eqref{3:PBWineq}. Convergence on the stated interval follows from Proposition \ref{3:fourformula} and the explicit right-hand side of \eqref{3:PBWineq}.
\end{proof}

\begin{proposition}\label{3:b2positive}
Let $X$ be as in Proposition \ref{3:fourformula}. If $a=b_2(X)>0$ and $0<R_X<1$, then $R_X\leq3/4$.
\end{proposition}
\begin{proof}
Set $t_0=3/4$. We will rule out $t_0<R_X<1$. Under this assumption, Proposition \ref{3:fourformula} allows evaluation at $t_0$ and gives
\begin{equation}\label{3:positiveeval}
 0<P_{\Omega X}(t_0)^{-1}
 \leq \frac{1+t_0}{h(t_0)}-t_0(1-at_0+rt_0^2),
\end{equation}
where we have omitted the two nonpositive terms involving $b,c$.

Suppose first that $a\geq3$. If $r\leq a^2/4$, the polynomial $1-at+rt^2$ has a positive root $t_1\leq 2/a\leq2/3$ (when $r=0$, take $t_1=1/a$). Since $t_1<R_X$, evaluating \eqref{3:GSineq} at $t_1$ gives $0\geq1$, a contradiction.

If $r>a^2/4$, we use the weaker consequence $h(t_0)\geq(1+t_0)^a$ of \eqref{3:PBWineq}. For $a=3$, integrality gives $r\geq3$, whence the right-hand side of \eqref{3:positiveeval} is at most
\[
 \left(\frac74\right)^{-2}
 -\frac34\left(1-3\cdot\frac34+3\cdot\frac9{16}\right)
 =\frac{16}{49}-\frac{21}{64}<0.
\]
For $a\geq4$, we have
\[
 1-at_0+rt_0^2>\left(1-\frac{at_0}{2}\right)^2\geq\frac14,
 \qquad (1+t_0)^{1-a}\leq\frac{64}{343}.
\]
The right-hand side of \eqref{3:positiveeval} is therefore less than $64/343-3/16<0$. This proves the assertion when $a\geq3$.

Next suppose that $a=2$. Since $\dim\mathbb L^2(U)=3$, there are four possible values of $r$.

If $r=0$, the same evaluation of \eqref{3:GSineq} at $1/2$ rules out $R_X>t_0$. If $r=2$, the degree-two factor in \eqref{3:PBWineq} is essential: it gives $h(t_0)\geq(1+t_0)^2/(1-t_0^2)$. Thus the right-hand side of \eqref{3:positiveeval} is at most
\[
 1-t_0-t_0(1-2t_0+2t_0^2)=\frac14-\frac{15}{32}<0.
\]
For $r=3$, the weaker bound $h(t_0)\geq(1+t_0)^2$ suffices, since the right-hand side is at most
\[
 \frac47-\frac34\left(1-2\cdot\frac34+3\cdot\frac9{16}\right)
 =\frac47-\frac{57}{64}<0.
\]

It remains to consider $r=1$. The relation spanning $S$ is a nonzero symmetric quadratic tensor on a two-dimensional vector space. Its rank is either one or two. Extension of scalars to $\mathbb C$ preserves all graded dimensions, so in rank one we may put the relation in the form $x^2$ and in rank two in the form $xy+yx$ (in each case rescaling the relation does not change the ideal). In rank one the algebra $A$ is the free product of $\mathbb C[x]/(x^2)$ and $\mathbb C[y]$ with both generators in degree one. Hence
\[
 h(t)^{-1}=(1+t)^{-1}-t.
\]
Substitution into \eqref{3:roosgeneral} gives
\[
 P_{\Omega X}(t)^{-1}=1-2t+t^2-t^3-bt^2-ct^3.
\]
At $t_0$ the first four terms sum to $-23/64<0$, contradicting positivity. In rank two, the relation $xy+yx$ gives a basis of ordered monomials $x^iy^j$; thus $h(t)=(1-t)^{-2}$ and
\[
 P_{\Omega X}(t)^{-1}=(1-t)^2-bt^2-ct^3.
\]
If $b=c=0$, the radius is one, contrary to the hypothesis. Otherwise $bt_0^2+ct_0^3\geq t_0^3=27/64$, whereas $(1-t_0)^2=1/16$, again a contradiction.

Finally, if $a=1$, either $r=0$ or $r=1$. The corresponding core algebra $A$ has Hilbert series $(1-t)^{-1}$ or $1+t$. Formula \eqref{3:roosgeneral} becomes, respectively,
\[
 1-t-bt^2-ct^3,\qquad
 (1-t)(1+t^2)-bt^2-ct^3.
\]
For $b=c=0$ the radius in both cases is one. Otherwise the terms subtracted at $t_0$ have sum at least $27/64$. The two core expressions at $t_0$ have values $1/4$ and $25/64$, both strictly less than $27/64$. This gives a contradiction in all remaining cases and completes the proof.
\end{proof}

\begin{proof}[Proof of Theorem \ref{3:gapmain}]
Proposition \ref{3:b2positive} proves the bound when $b_2(X)>0$. In particular, such spaces have no growth rates in $(1,4/3)$. If $b_2(X)=0$, its minimal Lie model in Proposition \ref{3:fourformula} has zero differential and gives
\[
 X\simeq_{\Q}\bigvee^{b}S^3\vee\bigvee^{c}S^4,\qquad
 P_{\Omega X}(t)^{-1}=1-bt^2-ct^3,
\]
where $b=b_3(X)$ and $c=b_4(X)$. The condition $0<R_X<1$ implies $b+c\geq2$. For $3/4<R_X<1$, evaluating the reciprocal at $3/4$ gives
\[
 36b+27c<64.
\]
Together with $b+c\geq2$, this forces $(b,c)=(0,2)$ or $(1,1)$. The two positive radii are the roots in $(3/4,1)$ of $1-2t^3$ and $1-t^2-t^3$, respectively: both polynomials are strictly decreasing for positive $t$ and take opposite signs at $3/4$ and $1$. Their reciprocals are $2^{1/3}$ and $\vartheta$. The inequality $\vartheta>2^{1/3}$ follows by evaluating $x^3-x-1$ at $2^{1/3}$, where its value is $1-2^{1/3}<0$. If $R_X\leq3/4$, then $\lambda_X\geq4/3>2^{1/3}$. This proves the sharp global bound, the exact statement \eqref{3:smallrates}, and the asserted rational homotopy types.
\end{proof}

\begin{proof}[Proof of Corollary \ref{3:nonrealmain}]
For every $n\geq4$, the positive real number $2^{1/n}$ is a weak Perron number: the polynomial $x^n-2$ is irreducible by Eisenstein's criterion, and all its roots have the same modulus. It lies strictly between one and $2^{1/3}$, so Theorem \ref{3:gapmain} excludes it. These numbers are pairwise distinct.

There are also strictly dominant examples. For $n\geq4$, let $\eta_n>1$ be the unique positive root greater than one of $x^n-x-1$. The polynomial is strictly increasing for $x\geq1$, and its value at $2^{1/3}$ is positive, since $(2^{1/3})^n\geq2\cdot2^{1/3}>2^{1/3}+1$. Thus $1<\eta_n<2^{1/3}$. If $z$ is any root, the inequality $|z|^n\leq|z|+1$ implies $|z|\leq\eta_n$. Equality requires equality in the triangle inequality for $z+1$, so $z$ must be positive real and equal to $\eta_n$. Consequently $\eta_n$ is a Perron number, irrespective of whether $x^n-x-1$ is irreducible. The sequence is strictly decreasing: at $x=\eta_n$ the polynomial $x^{n+1}-x-1$ is positive, whereas it is negative at one. Its limit is one by $\eta_n^n=\eta_n+1$. Theorem \ref{3:gapmain} excludes every $\eta_n$. This proves both infinitude assertions.
\end{proof}

\begin{remark}
Theorem \ref{3:main} and Theorem \ref{3:gapmain} describe different features of fixed-dimensional realization. In dimension four the algebraic degrees are unbounded even among formal spaces with rational loop space series, but the values of the exponential growth rates cannot approach one. The proof of the gap applies without either of those restrictions. In particular, a rational dependence between classes of Hilbert series, such as that in \cite{AG}, cannot imply realization of all weak Perron numbers in this dimension.
\end{remark}

\section{Examples and further questions}\label{last}
We conclude with several examples illustrating the arithmetic step and the dimension restriction.
\begin{example}\label{3:exfour}
For $m=3$ and $k=1$, Proposition \ref{3:skeletseries} gives
\[
 Q_{3,1}(t)=1-3t+3t^2-t^3-t^4.
\]
Take $c=4$. Since $3+4>1+3+1+1$, Lemma \ref{3:rouche} applies to
\[
 f(x)=x^4-7x^3+3x^2-x-1.
\]
The largest positive root $\alpha$ is a Pisot unit of degree four, and the space
\[
 \sk_4((S^2)^3)\vee\bigvee^4 S^2
\]
has Poincar\'e series $(1-7t+3t^2-t^3-t^4)^{-1}$ and radius $\alpha^{-1}$. Its only positive-degree rational Betti numbers are $b_2=7$ and $b_4=3$.
\end{example}
\begin{example}
For $m=4$ and $k=1$, we have
\[
 Q_{4,1}(t)=1-4t+6t^2-4t^3-3t^4+t^5.
\]
Taking $c=12$ gives $4+c=16>1+6+4+3+1$. The reciprocal polynomial
\[
 x^5-16x^4+6x^3-4x^2-3x+1
\]
is irreducible and its real root greater than one is a Pisot unit of degree five. This root is the reciprocal radius of a four-dimensional space with $b_2=16$ and $b_4=6$. In particular, four-dimensional examples need not have growth rates of degree at most three.
\end{example}
\begin{example}
For $k=2$ and $m=3$, the six-dimensional space $Y_{3,2}$ has reciprocal series
\[
 Q_{3,2}(t)=1-3t^2+3t^4-t^6-t^7.
\]
Wedging $c$ copies of $S^3$ gives denominator $1-(3+c)t^2+3t^4-t^6-t^7$. By Lemma \ref{3:hilbert}, for a density-one set of positive integer values of $c$ this polynomial is irreducible. For all such $c\geq2$ the radius has degree seven. By increasing $m$ the same construction gives radii of degrees $2m+1$ in dimension six, without decreasing connectivity.
\end{example}

For a fixed $k$, Theorem \ref{3:main} is a complete determination of the supremum of algebraic degrees. Corollary \ref{3:stableclass} also gives a description of all radii below the critical dimension. In the critical dimension, however, the present argument gives families of radii, rather than a classification of the set of radii itself. In particular, Theorem \ref{3:fixedfamily} does not assert that every positive integer occurs as an algebraic degree for a fixed $k>1$. The degrees obtained there form the sequence $mk+1$. It is natural to ask which other degrees occur in this dimension, and whether the construction can be modified to realize all sufficiently large degrees.

Theorem \ref{3:gapmain} gives an exact classification of the exponential rates below $4/3$, and Corollary \ref{3:nonrealmain} rules out the unrestricted realization of weak Perron numbers in dimension four. It remains to determine which prescribed Perron numbers of size at least $4/3$ can occur. In particular, the existence of infinitely many Pisot units in each degree does not give a classification of individual Pisot units. One may also ask, for each fixed $k>1$, whether there is a sharp lower bound for exponential growth rates in dimension $2k+2$ analogous to the four-dimensional gap. The arithmetic degree theorem by itself does not answer that question.

Finally, our critical-dimensional examples are formal but non-coformal. It would be useful to determine the restrictions on the possible growth rates when additional conditions, such as Poincar\'e duality, are imposed. These problems concern the arithmetic information retained by low-dimensional rational homotopy types and are distinct from the question of whether a given radius is realizable in unrestricted dimension.


\begin{thebibliography}{99}

\bibitem{AV}
N. Aisbett and V. D. Volodin, Geometric realization of $\gamma$-vectors of subdivided cross polytopes, \textit{Electron. J. Combin.} \textbf{27} (2020), no.~2, Paper No.~P2.43, 12~pp.,
\href{https://doi.org/10.37236/9301}{doi:\nolinkurl{10.37236/9301}}.

\bibitem{AG}
D. J. Anick and T. H. Gulliksen, Rational dependence among Hilbert and Poincar\'e series,
\textit{J. Pure Appl. Algebra} \textbf{38} (1985), no.~2--3, 135--157,
\href{https://doi.org/10.1016/0022-4049(85)90005-2}{doi:\nolinkurl{10.1016/0022-4049(85)90005-2}}.

\bibitem{Babenko}
I. K. Babenko, Problems of growth and rationality in algebra and topology, \textit{Russian Math. Surveys} \textbf{41} (1986), no.~2, 117--175,
\href{https://doi.org/10.1070/RM1986v041n02ABEH003243}{doi:\nolinkurl{10.1070/RM1986v041n02ABEH003243}}.

\bibitem{BT}
P. Beben and S. Theriault, The loop space homotopy type of simply-connected four-manifolds and their generalizations, \textit{Adv. Math.} \textbf{262} (2014), 213--238,
\href{https://doi.org/10.1016/j.aim.2014.05.015}{doi:\nolinkurl{10.1016/j.aim.2014.05.015}}.

\bibitem{Berglund}
A. Berglund, Koszul spaces,
\textit{Trans. Amer. Math. Soc.} \textbf{366} (2014), no.~9, 4551--4569,
\href{https://doi.org/10.1090/S0002-9947-2014-05935-7}{doi:\nolinkurl{10.1090/S0002-9947-2014-05935-7}}.

\bibitem{BR}
J. Berstel and C. Reutenauer, \textit{Noncommutative Rational Series with Applications}, Encyclopedia of Mathematics and its Applications, vol.~137, Cambridge University Press, Cambridge, 2011, xiii+248~pp.,
\href{https://doi.org/10.1017/CBO9780511760860}{doi:\nolinkurl{10.1017/CBO9780511760860}}.

\bibitem{DDP}
A. Bridy and D. Garton, Dynamically distinguishing polynomials, \textit{Res. Math. Sci.} \textbf{4} (2017), Paper No.~13, 17~pp.,
\href{https://doi.org/10.1186/s40687-017-0103-3}{doi:\nolinkurl{10.1186/s40687-017-0103-3}}.

\bibitem{Brunotte}
H. Brunotte, Algebraic properties of weak Perron numbers, \textit{Tatra Mt. Math. Publ.} \textbf{56} (2013), 27--33,
\href{https://doi.org/10.2478/tmmp-2013-0023}{doi:\nolinkurl{10.2478/tmmp-2013-0023}}.

\bibitem{BG}
P. Bubenik and L. H. Gold, Graph products of spheres, associative graded algebras and Hilbert series, \textit{Math. Z.} \textbf{268} (2011), no.~3--4, 821--836,
\href{https://doi.org/10.1007/s00209-010-0697-2}{doi:\nolinkurl{10.1007/s00209-010-0697-2}}.

\bibitem{BP}
V. M. Buchstaber and T. E. Panov, \textit{Toric Topology}, Mathematical Surveys and Monographs, vol.~204, American Mathematical Society, Providence, RI, 2015, xiii+518~pp.,
\href{https://doi.org/10.1090/surv/204}{doi:\nolinkurl{10.1090/surv/204}}.

\bibitem{Dobrinskaya}
N. Dobrinskaya, Loops on polyhedral products and diagonal arrangements, preprint (2009), \href{https://arxiv.org/abs/0901.2871}{arXiv:0901.2871}.

\bibitem{Dotsenko}
V. Dotsenko, Homotopy invariants for $\overline{\mathcal M}_{0,n}$ via Koszul duality, \textit{Invent. Math.} \textbf{228} (2022), no.~1, 77--106,
\href{https://doi.org/10.1007/s00222-021-01081-x}{doi:\nolinkurl{10.1007/s00222-021-01081-x}}.

\bibitem{FHL}
Y. F\'elix, S. Halperin and J.-M. Lemaire, The rational LS category of products and of Poincar\'e duality complexes, \textit{Topology} \textbf{37} (1998), no.~4, 749--756,
\href{https://doi.org/10.1016/S0040-9383(97)00061-X}{doi:\nolinkurl{10.1016/S0040-9383(97)00061-X}}.

\bibitem{FHT}
Y. F\'elix, S. Halperin and J.-C. Thomas, \textit{Rational Homotopy Theory},
Graduate Texts in Mathematics, vol.~205, Springer-Verlag, New York, 2001, xxxii+535~pp.,
\href{https://doi.org/10.1007/978-1-4613-0105-9}{doi:\nolinkurl{10.1007/978-1-4613-0105-9}}.

\bibitem{FHTtorsion}
Y. F\'elix, S. Halperin and J.-C. Thomas, Torsion primes in loop space homology, \textit{Topology} \textbf{43} (2004), no.~2, 493--496,
\href{https://doi.org/10.1016/S0040-9383(03)00048-X}{doi:\nolinkurl{10.1016/S0040-9383(03)00048-X}}.

\bibitem{FT}
Y. F\'elix and J.-C. Thomas, The radius of convergence of Poincar\'e series of loop spaces,
\textit{Invent. Math.} \textbf{68} (1982), no.~2, 257--274,
\href{https://doi.org/10.1007/BF01394059}{doi:\nolinkurl{10.1007/BF01394059}}.

\bibitem{Gal}
S. R. Gal, Real root conjecture fails for five- and higher-dimensional spheres, \textit{Discrete Comput. Geom.} \textbf{34} (2005), no.~2, 269--284,
\href{https://doi.org/10.1007/s00454-005-1171-5}{doi:\nolinkurl{10.1007/s00454-005-1171-5}}.

\bibitem{HL}
S. Halperin and J.-M. Lemaire, Suites inertes dans les alg\`ebres de Lie gradu\'ees (``Autopsie d'un meurtre II''), \textit{Math. Scand.} \textbf{61} (1987), 39--67,
\href{https://doi.org/10.7146/math.scand.a-12190}{doi:\nolinkurl{10.7146/math.scand.a-12190}}.

\bibitem{Lind}
D. A. Lind, The entropies of topological Markov shifts and a related class of algebraic integers, \textit{Ergodic Theory Dynam. Systems} \textbf{4} (1984), no.~2, 283--300,
\href{https://doi.org/10.1017/S0143385700002443}{doi:\nolinkurl{10.1017/S0143385700002443}}.

\bibitem{LXL}
J. Liu, S. Xie and X. Liu, Algebraic equation and the radius of convergence of Poincar\'e series,
\textit{Bol. Soc. Mat. Mex.} (3) \textbf{27} (2021), no.~1,
\href{https://doi.org/10.1007/s40590-021-00311-9}{doi:\nolinkurl{10.1007/s40590-021-00311-9}}.

\bibitem{Lofwall}
C. L\"ofwall, Hilbert series, Poincar\'e series and homotopy Lie algebras of graded algebras -- a seminar, preprint (2021), \href{https://arxiv.org/abs/2103.07735}{arXiv:2103.07735}.

\bibitem{MSS}
M. Mastroeni, H. Schenck and M. Stillman, Quadratic Gorenstein rings and the Koszul property II, \textit{Int. Math. Res. Not. IMRN} (2023), no.~2, 1461--1482,
\href{https://doi.org/10.1093/imrn/rnab297}{doi:\nolinkurl{10.1093/imrn/rnab297}}.

\bibitem{May}
J. P. May, \textit{The Geometry of Iterated Loop Spaces}, Lecture Notes in Mathematics, vol.~271, Springer, Berlin, 1972, ix+175~pp.,
\href{https://doi.org/10.1007/BFb0067491}{doi:\nolinkurl{10.1007/BFb0067491}}.

\bibitem{McMullen}
C. T. McMullen, Entropy and the clique polynomial, \textit{J. Topol.} \textbf{8} (2015), no.~1, 184--212,
\href{https://doi.org/10.1112/jtopol/jtu022}{doi:\nolinkurl{10.1112/jtopol/jtu022}}.

\bibitem{MM}
J. W. Milnor and J. C. Moore, On the structure of Hopf algebras,
\textit{Ann. of Math.} (2) \textbf{81} (1965), no.~2, 211--264,
\href{https://doi.org/10.2307/1970615}{doi:\nolinkurl{10.2307/1970615}}.

\bibitem{NM}
J. Neisendorfer and T. Miller, Formal and coformal spaces,
\textit{Illinois J. Math.} \textbf{22} (1978), no.~4, 565--580,
\href{https://doi.org/10.1215/ijm/1256048467}{doi:\nolinkurl{10.1215/ijm/1256048467}}.

\bibitem{NP}
E. Nevo and T. K. Petersen, On $\gamma$-vectors satisfying the Kruskal--Katona inequalities, \textit{Discrete Comput. Geom.} \textbf{45} (2011), no.~3, 503--521,
\href{https://doi.org/10.1007/s00454-010-9243-6}{doi:\nolinkurl{10.1007/s00454-010-9243-6}}.

\bibitem{Priddy}
S. B. Priddy, Koszul resolutions, \textit{Trans. Amer. Math. Soc.} \textbf{152} (1970), 39--60,
\href{https://doi.org/10.2307/1995637}{doi:\nolinkurl{10.2307/1995637}}.

\bibitem{Roos}
J.-E. Roos, Relations between the Poincar\'e--Betti series of loop spaces and of local rings, in \textit{S\'eminaire d'Alg\`ebre Paul Dubreil} (Paris, 1977--1978), Lecture Notes in Math., vol.~740, Springer, Berlin, 1979, pp.~285--322,
\href{https://doi.org/10.1007/BFb0071068}{doi:\nolinkurl{10.1007/BFb0071068}}.

\bibitem{Serre}
J.-P. Serre, \textit{Topics in Galois Theory}, 2nd ed., Research Notes in Mathematics, vol.~1, A K Peters, Wellesley, MA, 2008, xvi+120~pp., \href{https://www.routledge.com/Topics-in-Galois-Theory/Serre/p/book/9781568814124}{ISBN 978-1-56881-412-4}.

\bibitem{SV}
L. Stanton and F. Vylegzhanin, A colimit decomposition for the loop homology of polyhedral products, preprint (2026), \href{https://arxiv.org/abs/2604.25344}{arXiv:2604.25344}.

\end{thebibliography}
\end{document}